\documentclass[12pt,reqno]{amsart}
\usepackage{latexsym,amsmath,amssymb, amsthm, mathscinet}
\usepackage{cases, verbatim}
\usepackage{iftex}
\ifpdf
  \usepackage{graphicx}
\else
  \usepackage[dvipdfmx]{graphicx}
\fi
\usepackage{bmpsize}
\usepackage{float}
\usepackage{tikz}
\usetikzlibrary{calc} 

\newcommand{\canonicalsimplex}[3]{%
  \coordinate (ej) at (0,0);
  \coordinate (ek) at (6,0);
  \coordinate (ei) at (3,{3*sqrt(3)});
  \coordinate (s)  at (2.72,2.84);
  \coordinate (ij) at ($(ej)!{2/3}!(ei)$);
  \coordinate (ik) at ($(ei)!.25!(ek)$);
  \coordinate (jk) at ($(ej)!.40!(ek)$);
  \coordinate (up)   at ($(s)!5!(ik)$);
  \coordinate (down) at ($(s)!2!(jk)$);
  \begin{scope}
    \clip (-.70,-1.60) rectangle (7.55,6.45);
    \fill[blue!13] (s)--(up)--(9,9)--(9,-3)--(down)--cycle;
    \fill[blue!26] (s)--(ik)--(ek)--(jk)--cycle;
    \foreach \a/\b in {ej/ei,ei/ek,ej/ek}
      \draw[black!65,line width=.45pt]
        ($(\a)!-.5!(\b)$)--($(\a)!1.5!(\b)$);
    \draw[black!65,line width=.45pt]
      ($(s)!6!(ij)$)--(s)--(up) (s)--(down);
    \draw[line width=.75pt] (ej)--(ei)--(ek)--cycle;
    \draw[black!55,line width=.65pt] (ij)--(s)--(ik) (s)--(jk);
    \node[fill=blue!26,inner sep=.7pt] at (4.15,1.25) {$B^k$};
  \end{scope}
  \foreach \p in {ei,ej,ek}
    \fill (\p) circle[radius=1.15pt];
  \node[right=2pt] at (ei) {$#1$};
  \node[below=3pt] at (ej) {$#2$};
  \node[below=3pt] at (ek) {$#3$};
}

\usepackage{amsfonts,amsmath,amsthm, amssymb}
\usepackage{cases}
\usepackage{color}
\usepackage{enumerate}
\usepackage{bm}
\ifpdf
  \usepackage[hidelinks,bookmarksnumbered,pdfencoding=auto]{hyperref}
\else
  \usepackage[dvipdfmx,hidelinks,bookmarksnumbered,pdfencoding=auto]{hyperref}
\fi

\theoremstyle{plain}
\newtheorem{theorem}{Theorem}[section]
\newtheorem{lemma}[theorem]{Lemma}

\newtheorem{corollary}[theorem]{Corollary}
\theoremstyle{remark}

\numberwithin{equation}{section}

\newcommand{\E}{\mathbb{E}}

\newcommand{\R}{\mathbb{R}}

\newcommand{\Z}{\mathbb{Z}}

\newcommand{\cL}{\mathcal{L}}

\newcommand{\AC}{{\rm AC\,}}

\newcommand{\Lip}{{\rm Lip\,}}

\newcommand{\del}{\delta}

\newcommand{\lam}{\lambda}

\newcommand{\Lam}{\Lambda}

\title[Small-noise and large-population limits]
{Small-Noise and Large-Population Limits for Exit Costs and Stationary Distributions in Population Games}

\author{Hung V. Tran}
\address[H. V. Tran]{
Department of Mathematics, University of Wisconsin Madison, Van Vleck Hall, 480 Lincoln Drive, Madison, Wisconsin 53706, USA}
\email{hung@math.wisc.edu}

\makeatletter
\@namedef{subjclassname@2020}{\textup{2020} Mathematics Subject Classification}
\makeatother

\date{\today}

\begin{document}

\begin{abstract}
We study the exit costs and stationary distributions for noisy best-response dynamics in the small-noise and large-population limits.
For continuous games with finite strategies, the finite-noise cost of leaving a strict best-response region is the maximal subsolution to a Hamilton--Jacobi equation with zero exit data. 
It converges uniformly on the full simplex to the zero-noise exit cost when the scaled log choice probabilities converge uniformly on the payoff image.
For arbitrary pairs of states, uniform convergence to the zero-noise cost $D$ for every protocol with the prescribed rates is equivalent to $D=D_*$, where the cost $D_*$ is obtained by replacing each rate $\ell_j$ of $D$ by $\max\{\ell_j-\delta,0\}$ and letting $\delta\to0$.
This identity holds for every strict three-action affine coordination game.
In these games, if the revising agents' payoffs converge uniformly and the rate estimate holds uniformly on their common payoff range, the stationary exponent converges uniformly as the population grows to infinity and the noise vanishes jointly. 
Its limit is given by a directed tree formula on the three pure Nash equilibria.
\end{abstract}

\maketitle

\section{Introduction}\label{sec:intro}

Consider a population of $N$ agents who revise their strategies according to a noisy best-response protocol with noise level $\eta>0$.
For games with multiple locally stable Nash equilibria, the large deviation theory relates the costs of rare transitions between equilibria to the asymptotic behavior of the stationary distribution.
Does it matter for equilibrium selection whether we first let $\eta\to0$ or first let $N\to\infty$?
For two strategies, Sandholm \cite{S} used the birth--death structure of the population process to identify the stationary exponents for both orders of limits and for arbitrary simultaneous limits.
For more than two strategies, Sandholm and Staudigl \cite[Sections~5--7]{SS} characterized the transition costs and the stationary exponents when $\eta\to0$ first.
They asked in \cite[Section~8.1]{SS} whether the same conclusions hold when $N\to\infty$ first.
For background on the dynamics, see \cite{Bl, S-book}, and for the role of the order of limits in imitative dynamics see \cite{BiSa, S12}.

We first consider the cost of leaving a best-response region.
Sandholm, Tran, and Arigapudi \cite[Theorem~2]{STA} characterized the zero-noise target value as a maximal subsolution of a Hamilton--Jacobi equation on the simplex.
For logit choice, \cite[Question~1.5]{Tran} asks whether the finite-noise maximal subsolutions converge uniformly on the full simplex.
The two-strategy case and approximations on interior simplices were established in \cite[Theorems~1.7--1.9]{Tran}.
The boundary matters because the pure Nash equilibria are vertices of the simplex.
At these vertices, the finite-noise Hamiltonian degenerates, so convergence on interior simplices does not by itself control the costs of leaving a pure convention.
Our first theorem proves the full-simplex convergence for a general class of choice protocols.
Theorem~\ref{thm:main2} gives a criterion for point-to-point cost convergence and verifies it for strict three-strategy matrix coordination games.
Theorem~\ref{thm:intro-stationary} identifies the joint limit of the stationary exponent in these games as $N\to\infty$ and $\eta\to0$.

\subsection{The game and the choice protocol}
Let $n\ge2$ be the number of strategies. 
Set
\[
 X:=\{x\in[0,1]^n:\textstyle\sum_{i=1}^n x_i=1\},\qquad
 Y:=TX=\{v\in\R^n:\textstyle\sum_{i=1}^n v_i=0\}.
\]
The coordinate $x_i\in [0,1]$ is the share of agents using strategy $i$.
We write $X^\circ$ for the relative interior of $X$ and $e_i$ for its $i$-th vertex.
Let $F:X\to\R^n$ be continuous, where $F_j(x)$ is the payoff to strategy $j$ at $x$.
For a payoff vector $\pi\in\R^n$, write 
\[
M(\pi):=\arg\max_k\pi_k, \qquad B^j:=\{x\in X:j\in M(F(x))\}.
\]
See Figure \ref{fig1}.

\begin{center}
    \begin{figure}[htp!]
\begin{tikzpicture}[
  x=8mm, y=8mm, line cap=round, line join=round,
  font=\small, every node/.style={inner sep=1.3pt},
  extension/.style={draw=black!65, line width=.45pt}]

  % Vertices of the simplex and the triple tie.
  \coordinate (ej) at (0,0);
  \coordinate (ek) at (6,0);
  \coordinate (ei) at (3,{3*sqrt(3)});
  \coordinate (s)  at (2.72,2.84);

  % Tie points on the sides of the simplex.
  \coordinate (ij) at ($(ej)!{2/3}!(ei)$);
  \coordinate (ik) at ($(ei)!0.25!(ek)$);
  \coordinate (jk) at ($(ej)!0.40!(ek)$);
  \coordinate (up)   at ($(s)!5!(ik)$);
  \coordinate (down) at ($(s)!2!(jk)$);

  % Shade the best-response region for k.
  \clip (-0.70,-1.60) rectangle (7.55,6.45);
  \fill[blue!13] (s) -- (up) -- (9,9) -- (9,-3) -- (down) -- cycle;
  \fill[blue!26] (s) -- (ik) -- (ek) -- (jk) -- cycle;

  % Extensions of the simplex sides and the tie lines.
  \foreach \a/\b in {ej/ei,ei/ek,ej/ek}
    \draw[extension] ($(\a)!-0.5!(\b)$) -- ($(\a)!1.5!(\b)$);
  \draw[extension] ($(s)!6!(ij)$) -- (s) -- (up)
                   (s) -- (down);

  % Simplex and tie segments.
  \draw[line width=.75pt] (ej) -- (ei) -- (ek) -- cycle
                          (ij) -- (s) -- (ik)
                          (s) -- (jk);
  \foreach \p in {ei,ej,ek,ij,ik,jk,s}
    \fill (\p) circle[radius=1.1pt];

  \node[right]                       at (ei) {$e_i$};
  \node[below,xshift=2pt]            at (ej) {$e_j$};
  \node[below,xshift=-1pt]           at (ek) {$e_k$};
  %\node[above,xshift=2pt,yshift=1.5pt] at (s) {$x^{*}$};
  \node at (4.02,1.40) {$B^{k}$};
\end{tikzpicture}
\caption{Simplex $X$ with $n=3$}\label{fig1}
    \end{figure}
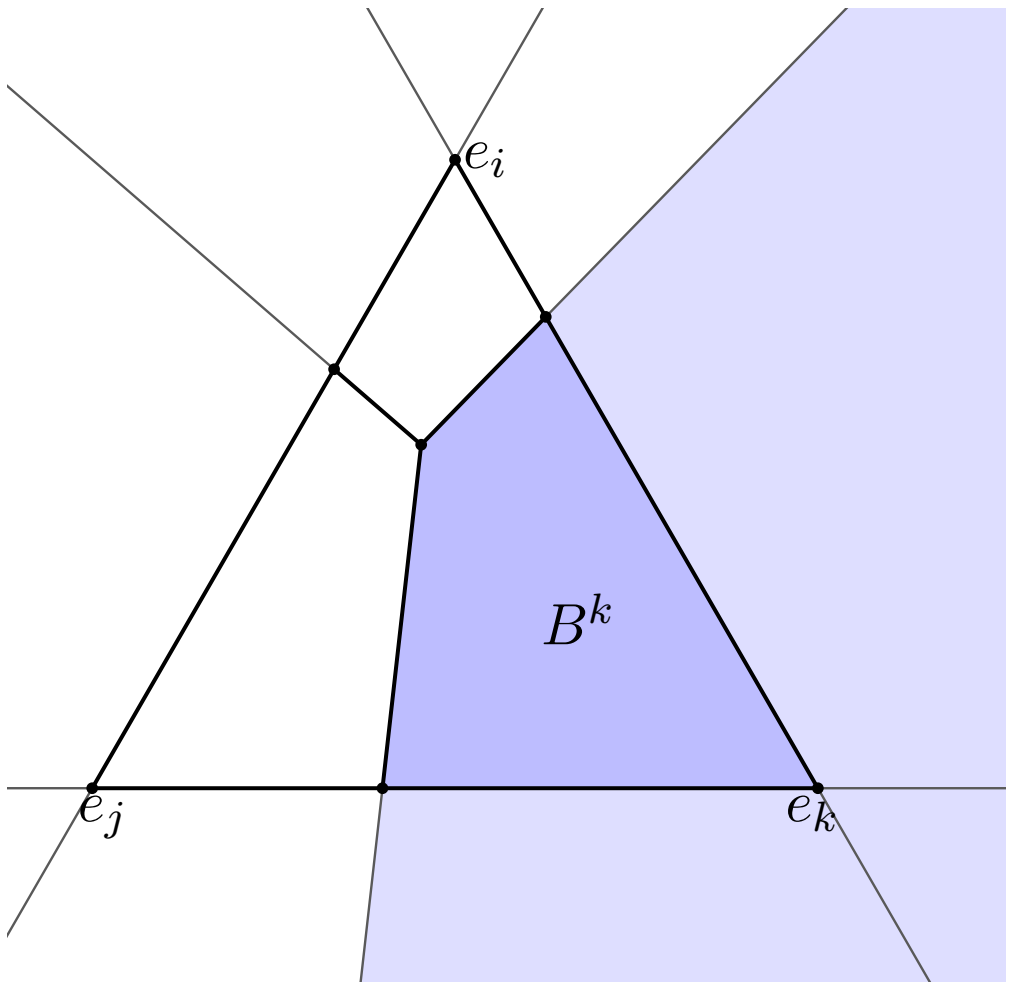
\end{center}

At noise level $\eta>0$, the protocol is a continuous map $\sigma^\eta:\R^n\to X^\circ$.
An agent facing $\pi$ chooses strategy $j$ with probability $\sigma_j^\eta(\pi)$.
We recall the assumptions of \cite[Section~2.2]{SS}. 
For every $\pi\in\R^n$ and $1\le j\le n$, the conditions on choice probabilities are
\begin{align}
 j\notin M(\pi)&\qquad \Longrightarrow\qquad
       \lim_{\eta\to0}\sigma_j^\eta(\pi)=0, \tag{P1}\label{ass:choice-suboptimal}\\
 j\in M(\pi)&\qquad \Longrightarrow\qquad
       \lim_{\eta\to0}\sigma_j^\eta(\pi)\text{ exists in }(0,1].
       \tag{P2}\label{ass:choice-optimal}
\end{align}
The conditions on the exponential rates are
\begin{align}
 &\Upsilon_j(\pi):=\lim_{\eta\to0}[-\eta\log\sigma_j^\eta(\pi)]
       \text{ exists in }[0,\infty)\text{ for every }\pi,j,
       \tag{U1}\label{eq:unlikelihood}\\
 &\Upsilon=(\Upsilon_1,\ldots,\Upsilon_n):\R^n\to[0,\infty)^n
       \text{ is continuous},\tag{U2}\label{ass:rate-continuity}\\
 &\Upsilon_j(\pi)=0\qquad\Longleftrightarrow\qquad j\in M(\pi)
       \quad\text{for every }\pi,j.\tag{U3}\label{ass:rate-zero}
\end{align}
Following \cite{SS}, we call $\Upsilon_j(\pi)$ the unlikelihood of choosing $j$ at $\pi$.
Write $q_j^\eta(x):=\sigma_j^\eta(F(x))$ and, when \eqref{eq:unlikelihood} holds, $\ell_j(x):=\Upsilon_j(F(x))$.

\subsection{The exit problem}
At state $x$, a uniformly chosen revising agent uses strategy $i$ with probability $x_i$.
If she chooses $j$, the vector of strategy counts changes by $e_j-e_i$.
In the population limit, the ordered pair $(i,j)$ has probability $x_i q_j^\eta(x)=x_i \sigma_j^\eta(F(x))$.
Write $\xi_x^\eta$ for this random change in counts, including the zero change when $i=j$.
One revision $i\to j$ changes the shares by $(e_j-e_i)/N$ in a time step of length $1/N$. 
See Figure \ref{fig:simplex-lattice-path}.
At scale $N/\eta$, its exponential weight is therefore $\exp((u_j-u_i)/\eta)$.
Taking the scaled log moment-generating function of the limiting count change gives the path Hamiltonian (see \cite[Theorem~3]{SS2}), for $(x,u)\in X \times Y$,
\begin{equation}\label{eq:Heta}
 H^\eta(x,u)=\eta\log\E\exp\big(u\cdot\xi_x^\eta/\eta\big)
 =\eta\log\sum_{i,j=1}^n x_iq_j^\eta(x)\exp\big((u_j-u_i)/\eta\big).
\end{equation}

Write $[s]_+:=\max\{s,0\}$. 
The finite-noise and zero-noise running costs are
\[
 L^\eta(x,v):=\sup_{u\in Y}\{u\cdot v-H^\eta(x,u)\},
 \qquad \cL(x,v):=\sum_{j=1}^n\ell_j(x)[v_j]_+.
\]
The second formula is used on the tangent cone
\[
 T_X(x):=\{v\in Y:v_i\ge0\text{ whenever }x_i=0\},
\]
and $\cL(x,v)=+\infty$ outside this cone.
Let 
\[
    D^\eta(x,y) := \inf_{\substack{\phi\in\AC([0,t],X),\,t>0\\\phi(0)=x,\, \phi(t)=y}} \int_0^t L^\eta(\phi(s),\dot \phi(s))\,ds,
\]
\[
    D(x,y) :=\inf_{\substack{\phi\in\AC([0,t],X),\,t>0\\\phi(0)=x,\, \phi(t)=y}} \int_0^t \cL(\phi(s),\dot \phi(s))\,ds.
\]
Here, for $t>0$, $\AC([0,t],X)$ is the set of all absolutely continuous paths from $[0,t]$ to $X$.
For a nonempty closed target $K\subset X$, set
\[
 V_K^\eta(x):=D^\eta(x,K):=\inf_{y\in K}D^\eta(x,y),
 \qquad V_K(x):=D(x,K):=\inf_{y\in K}D(x,y).
\]
For exit from the region where strategy $1$ is strictly optimal, the target is $Z:=\bigcup_{j\ne1} B^j$.

\smallskip

A central issue in the small-noise and large-population limits for exit costs and stationary distributions in population games is the distinction between convergence of local exponential rates and stability of global transition costs. 
The costs $D^\eta, D$ (and $V^\eta_K, V_K$) involve minimization over paths of unrestricted length, so small perturbations of the local rates may accumulate along candidate trajectories, which makes the stability questions extremely interesting and delicate. 

\begin{theorem}\label{thm:general-exit}
Let $F: X\to\R^n$ be continuous, and suppose $Z\ne\emptyset$.
Assume $q^\eta:X\to X^\circ$ are continuous and there are continuous functions $\ell_j:X\to[0,\infty)$ with $\{\ell_j=0\}=B^j$ such that
\begin{equation}\label{eq:exit-uniform}
 e_\eta:=\max_j\sup_{x\in X}|-\eta\log q_j^\eta(x)-\ell_j(x)|
       \longrightarrow0\qquad\text{as }\eta\to0.
\end{equation}
Then $V_Z^\eta$ is the maximal function $w\in C(X)\cap\Lip_{\mathrm{loc}}(X^\circ)$ satisfying
\[
\begin{cases}
 H^\eta(x,-Dw(x))\le0\qquad&\text{for a.e. }x\in X^\circ,\\
 w=0\qquad&\text{on }Z,
\end{cases}
\]
and
\[
 \lim_{\eta\to0}\|V_Z^\eta-V_Z\|_{L^\infty(X)}=0.
\]
\end{theorem}

Theorem \ref{thm:general-exit} applies to continuous games with any finite number of strategies, with uniform convergence up to every face and vertex of the simplex.
The rate assumption \eqref{eq:exit-uniform} concerns only the payoffs in $F(X)$.
Section~\ref{sec:exit-general} proves Theorem~\ref{thm:general-exit} and verifies \eqref{eq:exit-uniform} for logit choice.
For related transition problems, see \cite{Ari, SAS}, and for state constraints and applications, see \cite{Soner, CDL, KTT, Tr-book, GaoLiu, GaoHan}.

For arbitrary source and target states, let $D_\delta$ be the cost obtained by replacing each $\ell_j$ in $\cL$ by $[\ell_j-\delta]_+$, and set $D_*:=\lim_{\delta\to0}D_\delta$.
The infimum defining $D$ allows paths of arbitrarily large length, along which even small changes in the rates can accumulate.
The identity $D=D_*$ expresses the stability of the optimal cost under small downward perturbations of these rates.

On the three-strategy simplex, every affine payoff map has the form $F(x)=Ax$. Write $A^i$ for row $i$ and $A^i_j=F_i(e_j)$.
We call $F$ a \emph{strict three-action affine coordination game} if each $i$ is the unique best response at $e_i$, that is, if $A^i_i>A^j_i$ for all $i\ne j$.

\begin{theorem}\label{thm:main2}
Fix continuous rates $\ell_j\ge0$ with $\{\ell_j=0\}=B^j$. 
Then,
\[
 \begin{gathered}
 \displaystyle\lim_{\eta\to0}\|D^\eta-D\|_{L^\infty(X\times X)}=0\\
 \text{for every protocol satisfying \eqref{eq:exit-uniform} with these rates}
 \end{gathered}
 \qquad\Longleftrightarrow\quad D=D_*.
\]
The identity $D=D_*$ holds on $X\times X$ for every strict three-action affine coordination game $F(x)=Ax$, assuming \eqref{ass:rate-continuity}--\eqref{ass:rate-zero} for the unlikelihood.
\end{theorem}

Theorem~\ref{thm:envelope} gives sufficiency and necessity, and Theorem~\ref{thm:every-three} gives the three-action case. 

\subsection{The stationary distribution}
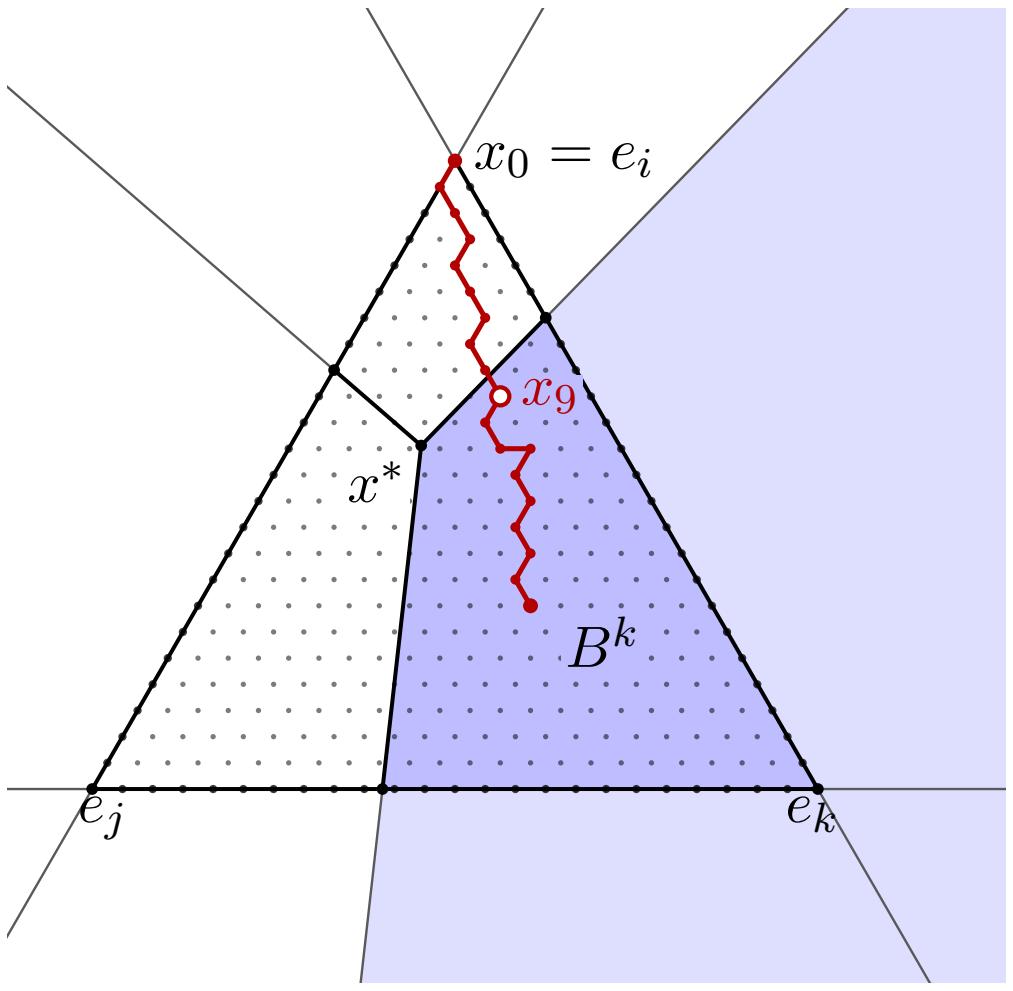
\begin{figure}[htbp]
\centering
\begin{tikzpicture}[
  x=8mm, y=8mm, line cap=round, line join=round,
  font=\small, every node/.style={inner sep=1.3pt},
  extension/.style={draw=black!65, line width=.45pt},
  revision/.style={draw=red!70!black, line width=.95pt}]

  \coordinate (ej) at (0,0);
  \coordinate (ek) at (6,0);
  \coordinate (ei) at (3,{3*sqrt(3)});
  \coordinate (s)  at (2.72,2.84);
  \coordinate (ij) at ($(ej)!{2/3}!(ei)$);
  \coordinate (ik) at ($(ei)!.25!(ek)$);
  \coordinate (jk) at ($(ej)!.40!(ek)$);
  \coordinate (up)   at ($(s)!5!(ik)$);
  \coordinate (down) at ($(s)!2!(jk)$);

  \clip (-.70,-1.60) rectangle (7.55,6.45);
  \fill[blue!13] (s) -- (up) -- (9,9) -- (9,-3) -- (down) -- cycle;
  \fill[blue!26] (s) -- (ik) -- (ek) -- (jk) -- cycle;

  % v-a-b is the state with counts (N-a-b,a,b) in the order (i,j,k).
  \def\populationN{24}
  \foreach \jcount in {0,...,\populationN}{
    \pgfmathtruncatemacro{\lastK}{\populationN-\jcount}
    \foreach \kcount in {0,...,\lastK}{
      \pgfmathtruncatemacro{\icount}{\lastK-\kcount}
      \fill[black,opacity=.52]
        (barycentric cs:ei=\icount,ej=\jcount,ek=\kcount)
        coordinate (v-\jcount-\kcount) circle[radius=.50pt];
    }
  }

  \foreach \a/\b in {ej/ei,ei/ek,ej/ek}
    \draw[extension] ($(\a)!-.5!(\b)$) -- ($(\a)!1.5!(\b)$);
  \draw[extension] ($(s)!6!(ij)$) -- (s) -- (up)  (s) -- (down);
  \draw[line width=.75pt] (ej) -- (ei) -- (ek) -- cycle
                          (ij) -- (s) -- (ik)  (s) -- (jk);
  \foreach \a in {0,...,\populationN}{
    \pgfmathtruncatemacro{\b}{\populationN-\a}
    \foreach \p in {v-\a-0,v-0-\a,v-\a-\b}
      \fill[black,opacity=.75] (\p) circle[radius=.78pt];
  }
  \foreach \p in {ei,ej,ek,ij,ik,jk,s}
    \fill (\p) circle[radius=1.1pt];

  % The ninth revision takes (16,3,5) to (15,3,6), the first state in B^k.
  \def\visited{1/0,1/1,1/2,2/2,2/3,2/4,3/4,3/5,3/6,
               4/6,4/7,3/8,4/8,4/9,5/9,5/10,6/10,6/11}
  \draw[revision] (v-0-0)
    \foreach \a/\b in \visited { -- (v-\a-\b) };
  \foreach \a/\b in \visited
    \fill[red!70!black] (v-\a-\b) circle[radius=.95pt];
  \fill[red!70!black] (v-0-0) circle[radius=1.35pt];
  \fill[red!70!black] (v-6-11) circle[radius=1.4pt];
  \draw[red!70!black,fill=white,line width=.8pt]
    (v-3-6) circle[radius=1.7pt];

  \node[right=2pt] at (ei) {$x_0=e_i$};
  \node[below,xshift=2pt] at (ej) {$e_j$};
  \node[below,xshift=-1pt] at (ek) {$e_k$};
  \node[below left=2pt,fill=white,inner sep=.7pt] at (s) {$x^*$};
  \node[right=3pt,fill=blue!26,text=red!70!black,inner sep=.7pt]
    at (v-3-6) {$x_9$};
  \node[fill=blue!26,inner sep=.9pt] at (4.22,1.22) {$B^k$};
\end{tikzpicture}
\caption{A discrete path on $X^N=X\cap N^{-1}\mathbb{Z}^3$.
Each step represents one revision. The open circle marks the first state
in $B^k$.}
\label{fig:simplex-lattice-path}
\end{figure}

With $N$ agents the state space is $X^N:=X\cap N^{-1}\Z^n$. Let $F^N: X^N\to\R^n$ be the finite-population payoff map.
A revising agent using strategy $i$ at $x$ faces the clever payoffs of \cite[(2)]{SS},
\[
 (\pi_i^N(x))_j:=F_j^N\bigl(x+(e_j-e_i)/N\bigr),\qquad x_i>0.
\]
Conditioning on her current strategy and her choice gives the transition matrix
\begin{equation}\label{eq:revision-kernel}
 P^{N,\eta}(x,y)=\sum_{i\,:\,x_i>0}\sum_{j=1}^n x_i\sigma_j^\eta(\pi_i^N(x))\,\mathbf1_{\{y\,=\,x+(e_j-e_i)/N\}}.
\end{equation}
See Figure \ref{fig:simplex-lattice-path}.
We assume that the clever payoffs converge uniformly,
\begin{equation}\label{eq:clever-convergence}
 \max_{x\in X^N}\max_{i\,:\,x_i>0}\|\pi_i^N(x)-F(x)\|_\infty
 \longrightarrow0\qquad\text{as }N\to\infty.
\end{equation}
At fixed $\eta$, this gives the limiting pair probabilities $x_iq_j^\eta(x)$ in \eqref{eq:Heta}.

Every transfer from an occupied strategy has positive probability, so the chain is irreducible.
Let $\mathcal T_y^N$ be the set of spanning trees on $X^N$ directed toward $y$.
The Markov chain tree theorem \cite{AT} gives the stationary law
\begin{equation}\label{eq:grid-tree-law}
 W^{N,\eta}(y):=
 \sum_{T\in\mathcal T_y^N}\prod_{(a,b)\in T}P^{N,\eta}(a,b),\qquad
 \mu^{N,\eta}(y)=\frac{W^{N,\eta}(y)}{\sum_{z\in X^N}W^{N,\eta}(z)}.
\end{equation}
We study its exponent from the large deviation theory viewpoint; for $x\in X^N$,
\begin{equation}\label{eq:intro-stationary}
 I_{N,\eta}(x):=-\frac{\eta}{N}\log\mu^{N,\eta}(x).
\end{equation}

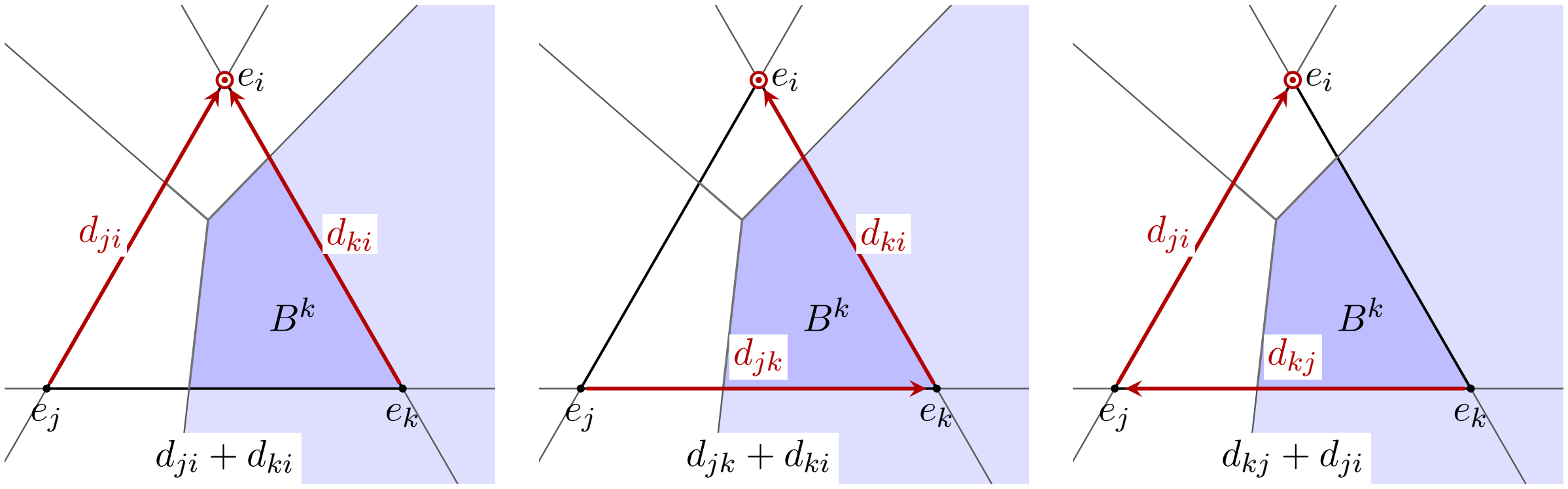
\begin{figure}[htbp]
\centering
\begin{tikzpicture}[
  x=6mm,
  y=6mm,
  line cap=round,
  line join=round,
  font=\small,
  every node/.style={inner sep=1.3pt},
  tree edge/.style={
    red!70!black,
    line width=1.1pt,
    -stealth,
    shorten <=2pt,
    shorten >=3pt
  },
  cost label/.style={
    fill=white,
    inner sep=1pt,
    text=red!70!black
  }
]

  \foreach \panel/\shift in {1/0,2/9,3/18}{
    \begin{scope}[shift={(\shift,0)}]

      \canonicalsimplex{e_i}{e_j}{e_k}

      % Highlight the root e_i.
      \draw[red!70!black,fill=white,line width=.85pt]
        (ei) circle[radius=2.2pt];
      \fill[red!70!black]
        (ei) circle[radius=.9pt];

      \ifcase\panel\relax
      \or
        % Tree 1: e_j -> e_i and e_k -> e_i.
        \draw[tree edge]
          (ej)--node[cost label,midway,left=2pt]
          {$d_{ji}$}(ei);

        \draw[tree edge]
          (ek)--node[cost label,midway,right=2pt]
          {$d_{ki}$}(ei);

        \node[fill=white,inner sep=2pt]
          at (3,-1.18) {$d_{ji}+d_{ki}$};

      \or
        % Tree 2: e_j -> e_k -> e_i.
        \draw[tree edge]
          (ej)--node[cost label,midway,above=2pt]
          {$d_{jk}$}(ek);

        \draw[tree edge]
          (ek)--node[cost label,midway,right=2pt]
          {$d_{ki}$}(ei);

        \node[fill=white,inner sep=2pt]
          at (3,-1.18) {$d_{jk}+d_{ki}$};

      \or
        % Tree 3: e_k -> e_j -> e_i.
        \draw[tree edge]
          (ek)--node[cost label,midway,above=2pt]
          {$d_{kj}$}(ej);

        \draw[tree edge]
          (ej)--node[cost label,midway,left=2pt]
          {$d_{ji}$}(ei);

        \node[fill=white,inner sep=2pt]
          at (3,-1.18) {$d_{kj}+d_{ji}$};

      \fi
    \end{scope}
  }

\end{tikzpicture}
\caption{Three directed trees on $K=\{e_i,e_j,e_k\}$ rooted at $e_i$.
An arrow $e_a\to e_b$ represents the cost $d_{ab}$.
The minimum of the three total costs is $t_i$.
}
\label{fig:rooted-trees}
\end{figure}

For a strict three-action affine coordination game, set $d_{ij}:=D(e_i,e_j)$.
For $\{i,j,k\}=\{1,2,3\}$, the least cost $t_i$ of a tree on the three pure Nash equilibria directed toward $e_i$ is
\begin{equation}\label{eq:convention-trees}
 t_i=\min\{d_{ji}+d_{ki},\ d_{jk}+d_{ki},\ d_{kj}+d_{ji}\}.
\end{equation}
See Figure \ref{fig:rooted-trees}.

\begin{theorem}[Stationary selection in three-strategy coordination games]\label{thm:intro-stationary}
Let $F(x)=Ax$ be a strict three-action affine coordination game.
Assume \eqref{eq:clever-convergence}, {\rm(P1)--(P2)}, and {\rm(U1)--(U3)}.
Suppose the convergence in {\rm(U1)} is uniform on a compact set containing $F(X)$ and all $\pi_i^N(x)$ with $x_i>0$ for all sufficiently large $N$.
With $t_i$ as in \eqref{eq:convention-trees}, set
\[
 I(x):=\min_i\{t_i+D(e_i,x)\}-\min_i t_i.
\]
Then,
\begin{equation}\label{eq:intro-joint}
 \lim_{\substack{N\to\infty\\\eta\to0}}
       \max_{x\in X^N}|I_{N,\eta}(x)-I(x)|=0.
\end{equation}
\end{theorem}

No restriction is imposed on the relative rates at which the population grows, and the noise vanishes.
Thus, the same optimal control costs determine the leading stationary exponent along every joint limiting sequence.
For strict three-action affine coordination games, our main results resolve Sandholm and Staudigl's open question \cite[Section~8.1]{SS} on the order of limits for stationary exponents, and in fact establish convergence along arbitrary joint limits.
Section~\ref{sec:stationary-proof} proves Theorem~\ref{thm:intro-stationary}. 
The reduction to the three pure Nash equilibria uses $D(x,e_i)=0$ whenever $i\in M(Ax)$.

\section{Full-simplex convergence of exit values}\label{sec:exit-general}

In this section, the hypotheses of Theorem~\ref{thm:general-exit} are always in force.
We write $V:=V_Z$, $V^\eta:=V_Z^\eta$, 
\begin{align*}
&c_j^\eta(x):=-\eta\log q_j^\eta(x),\\
 &M:=\max_j\|\ell_j\|_\infty,\\
 &\Omega:=X\setminus Z=\{x:F_1(x)>F_j(x)\text{ for all }j\ne1\}.
\end{align*}
An exit occurs as soon as a second strategy ties with strategy $1$ or a competitor is strictly better.
One always has $\overline{X\setminus B^1}\subseteq Z$, with closure relative to $X$.
The inclusion can be strict for a continuous game. 
For strict matrix coordination games, the two sets coincide, as we verify in Corollary~\ref{cor:logit-exit}.

Since $\cL$ is positively one-homogeneous in velocity, we may reparametrize any curve so that $\sum_j[\dot\phi_j]_+=1$ almost everywhere.
% The running cost $L^\eta$ and its dual $H^\eta$ are those of Section~\ref{sec:intro}.
% Gradients are taken in the affine span of $X$. Adding a common scalar to the components of the momentum leaves \eqref{eq:Heta} unchanged.
% We begin with two estimates that also apply to targets other than $Z$.

Denote by $\Lambda$ the set of probability matrices
\[
\Lambda:=\left\{(\lambda_{ij})_{i,j=1}^n\,:\, \lambda_{ij}\ge0,\ \sum_{i,j=1}^n\lambda_{ij}=1\right\}.
\]
For $\lam\in \Lam$, $\lambda_{ij}$ is the joint probability that the old strategy is $i$ and the new strategy is $j$. A diagonal pair $(i, i)$ gives zero change in counts.
The mean change in counts is
\[
 m(\lambda):=\sum_{i,j}\lambda_{ij}(e_j-e_i),\qquad
 m(\lambda)_k=\sum_i\lambda_{ik}-\sum_j\lambda_{kj}.
\]

\begin{lemma}\label{lem:general-entropy-box}
Fix $x\in X$ and $\eta>0$. 
For every $\lambda\in\Lambda$ with $m(\lambda)=v$, we have
\begin{equation}
 L^\eta(x,v)\le
 \eta\sum_{i,j}\lambda_{ij}\log\frac{\lambda_{ij}}{x_iq_j^\eta(x)}.
 \label{eq:exit-entropy}
\end{equation}
Here, a summand with $\lambda_{ij}=0$ is zero, and $a\log(a/0)=+\infty$ for $a>0$.
The infimum of the right-hand side over all $\lambda\in\Lambda$ with $m(\lambda)=v$ equals $L^\eta(x,v)$, with $\inf\emptyset=+\infty$.

Set
\[
h_j^\eta(x):=
\begin{cases}
    [\eta\log(x_j/q_j^\eta(x))]_+ \qquad &\text{if } x_j>0,\\
    0 \qquad &\text{if } x_j=0.
\end{cases}
\]
Then,
\begin{equation}\label{eq:general-box}
 \prod_{j=1}^n[0,h_j^\eta(x)]\ \subseteq\ \{p:H^\eta(x,p)\le0\},
 \qquad L^\eta(x,v)\ge\sum_j h_j^\eta(x)[v_j]_+.
\end{equation}
\end{lemma}
\begin{proof}
Put $r_{ij}:=x_iq_j^\eta(x)$, the probability of the revision $i\to j$ under the given protocol.
Write $S_\lambda:=\{(i,j):\lambda_{ij}>0\}$ and
\[
 R(\lambda\mid r):=\sum_{(i,j)\in S_\lambda}\lambda_{ij}\log\frac{\lambda_{ij}}{r_{ij}}.
\]
If $r_{ij}=0$ for some $(i,j)\in S_\lambda$, then the right-hand side of \eqref{eq:exit-entropy} is $+\infty$ and the inequality holds. 
Otherwise, for every $p\in Y$, \eqref{eq:Heta} and Jensen's inequality give
\begin{align*}
 H^\eta(x,p)
 &=\eta\log\sum_{i,j} r_{ij}e^{(p_j-p_i)/\eta}\\
 &\ge \eta\log\sum_{(i,j)\in S_\lambda}\lambda_{ij}\frac{r_{ij}e^{(p_j-p_i)/\eta}}{\lambda_{ij}}\\
 &\ge \eta\sum_{(i,j)\in S_\lambda}\lambda_{ij}\log\frac{r_{ij}e^{(p_j-p_i)/\eta}}{\lambda_{ij}}\\
 &=p\cdot v-\eta R(\lambda\mid r),
\end{align*}
where the last equality uses $\sum_{i,j}\lambda_{ij}(p_j-p_i)=p\cdot m(\lambda)=p\cdot v$.
Taking the supremum over $p\in Y$ yields
\[
 L^\eta(x,v)=\sup_{p\in Y}\{p\cdot v-H^\eta(x,p)\}\le\eta R(\lambda\mid r),
\]
which is \eqref{eq:exit-entropy}.

For the infimum formula, let
\[
G(v):=\inf_{\substack{\lam\in \Lam\\m(\lambda)=v}}\eta R(\lambda\mid r).
\]
Its convex conjugate satisfies
\[
 G^*(p)=\sup_{\lam\in \Lam}\{p\cdot m(\lambda)-\eta R(\lambda\mid r)\}\le H^\eta(x,p).
\]
For each $p$, take
\[
 \lambda^p_{ij}:=r_{ij}\exp\!\left(\frac{p_j-p_i-H^\eta(x,p)}{\eta}\right).
\]
By \eqref{eq:Heta}, $\sum_{i,j}\lambda^p_{ij}=1$. 
Summing $\eta\log(\lambda^p_{ij}/r_{ij})=p_j-p_i-H^\eta(x,p)$ against $\lambda^p$ on its support gives $p\cdot m(\lambda^p)-\eta R(\lambda^p\mid r)=H^\eta(x,p)$. 
Thus, $G^*=H^\eta(x,\cdot)$.
By the Legendre transform, $G=G^{**}=L^\eta(x,\cdot)$.

It suffices to check the vertices of the box since $H^\eta$ is convex in $p$. 
At a vertex, let $J$ be the set of indices to their positive upper endpoints, and put $Q=\sum_{j\in J}(x_j-q_j^\eta(x))$.
For $j\in J$, $x_j e^{-p_j/\eta}=q_j^\eta(x)$ and
$q_j^\eta(x)e^{p_j/\eta}=x_j$. 
At all other indices, $p_j=0$. 
Thus,
\[
 \exp(H^\eta(x,p)/\eta)=
 \left(\sum_i x_i e^{-p_i/\eta}\right)\left(\sum_j q_j^\eta(x)e^{p_j/\eta}\right)=(1-Q)(1+Q)\le1.
\]
No coordinate with $x_j=0$ is in $J$. 
Taking the supremum of $p\cdot v-H^\eta(x,p)$ for $p\in \prod_{j=1}^n[0,h_j^\eta(x)]$ gives 
\[
L^\eta(x,v)\ge\sum_j h_j^\eta(x)[v_j]_+.
\]
\end{proof}

\begin{lemma}\label{lem:general-transfer}
Let $x,y\in X$ with $d:=\|y-x\|_1/2>0$. 
Parametrize the line segment from $x$ to $y$ by $\phi(t):=x+t(y-x)/d$ for $0\le t\le d$. 
Then,
\begin{equation}\label{eq:exit-transfer}
 \int_0^d L^\eta(\phi(t),\dot\phi(t))\,dt
 \le D_\eta(x,y):=(M+e_\eta)d+\eta d(1-\log d).
\end{equation}
For $x=y$, set $D_\eta(x,x):=0$. 

For every nonempty closed target $K\subseteq X$, $V_K^\eta(x)=D^\eta(x,K)=\inf_{y\in K}D^\eta(x,y)$ is the maximal function $w\in C(X)\cap\Lip_{\mathrm{loc}}(X^\circ)$ satisfying
\[
\begin{cases}
 H^\eta(x,-Dw(x))\le0\qquad&\text{for a.e. }x\in X^\circ,\\
 w=0\qquad&\text{on }K,
\end{cases}
\]
\end{lemma}

\begin{proof}
For $d>0$, put $v=(y-x)/d$, $a_i=[-v_i]_+$, and $b_j=[v_j]_+$.
Since $\sum_i v_i=0$ and $\|v\|_1=2$, we have $\sum_i a_i=\sum_j b_j=1$.
Thus, $\lambda_{ij}:=a_i b_j$ is a probability matrix.
For $a_i b_j>0$ and $0\le t<d$,
\[
 \phi_i(t)=y_i+(d-t)a_i\ge(d-t)a_i,\qquad
 \frac{\lambda_{ij}}{\phi_i(t)q_j^\eta(\phi(t))}
 \le\frac{b_j}{(d-t)q_j^\eta(\phi(t))}.
\]
Using \eqref{eq:exit-entropy}, $b_j\le1$, and $c_j^\eta\le M+e_\eta$, we obtain
\begin{align*}
 L^\eta(\phi(t),v)
 &\le \sum_j b_j c_j^\eta(\phi(t))-\eta\log(d-t)\\
 &\le M+e_\eta-\eta\log(d-t).
\end{align*}
Integrate this inequality to yield
\[
\int_0^d L^\eta(\phi(t),\dot\phi(t))\,dt
 \le (M+e_\eta)d+\eta \int_0^d-\log(d-t)\,dt=(M+e_\eta)d+\eta d(1-\log d).
\]

Using \eqref{eq:exit-transfer}, appending a path from $y$ to $K$ within $\epsilon$ of $V_K^\eta(y)$, letting $\epsilon\to0$, and interchanging $x$ and $y$ gives
\[
|V_K^\eta(x)-V_K^\eta(y)|\le D_\eta(x,y).
\]
The above estimate applies to every admissible subsolution $w$. 
On an interior compact set, mollifying $w$ in the affine span gives 
\[
H^\eta(x,-Dw_\epsilon)\le o(1)
\]
uniformly there by convexity, continuity and the local gradient bound. 
See \cite[Proposition 2]{STA} or \cite[Chapter 2]{Tr-book}.
Integrating the conjugate inequality and taking $\epsilon\to0$ gives
\[
w(x)-w(y)\le\int_0^T L^\eta(\phi,\dot\phi)\,dt
\]
on each interior compact path $\phi \in \AC([0,T],X)$ with $\phi(0)=x$ and $\phi(T)=y$.
For boundary endpoints, approximate them by interior points and use \eqref{eq:exit-transfer} to conclude. 

The claim that $V_K^\eta$ is the maximal subsolution follows from \cite{STA} and \cite[Chapter 2]{Tr-book}.

\end{proof}

\begin{lemma}\label{lem:general-recovery}
Let $K\subseteq X$ be a nonempty closed target.
For $x\in X$,
\[
\limsup_{\eta\to0}V_K^\eta(x)\le V_K(x).
\]
\end{lemma}
\begin{proof}
Let $x^*=(1/n,\ldots,1/n)$ be the barycenter of $X$.

Fix $x\in X$. 
Take a path $\phi:[0,T] \to X$ for $V_K(x)$ with $\phi(0)=x$, $\phi(T)=z\in K$, and $\frac12\|\dot\phi(s)\|_1=1$ for a.e. $s\in [0,T]$.
For $\del\in (0,1)$, set 
\[
\tilde \phi(s)=(1-\del)\phi\left(\frac{s}{1-\del}\right)+\del x^* \qquad \text{for $s\in [0,(1-\del)T]$.}
\]

\begin{figure}[htbp]
\centering
\begin{tikzpicture}[
  x=8mm, y=8mm, line cap=round, line join=round,
  font=\small, every node/.style={inner sep=1.3pt},
  extension/.style={draw=black!65, line width=.45pt},
  original/.style={blue!70!black, line width=1.1pt},
  contracted/.style={red!70!black, line width=1.1pt, densely dashed}]

  % Reference simplex and best-response regions from Figure 1.
  \coordinate (ej) at (0,0);
  \coordinate (ek) at (6,0);
  \coordinate (ei) at (3,{3*sqrt(3)});
  \coordinate (tie) at (2.72,2.84);
  \coordinate (ij) at ($(ej)!{2/3}!(ei)$);
  \coordinate (ik) at ($(ei)!.25!(ek)$);
  \coordinate (jk) at ($(ej)!.40!(ek)$);
  \coordinate (up) at ($(tie)!5!(ik)$);
  \coordinate (down) at ($(tie)!2!(jk)$);

  \clip (-.70,-1.60) rectangle (7.55,6.45);
  \fill[blue!13] (tie) -- (up) -- (9,9) -- (9,-3) -- (down) -- cycle;
  \fill[blue!26] (tie) -- (ik) -- (ek) -- (jk) -- cycle;
  \foreach \a/\b in {ej/ei,ei/ek,ej/ek}
    \draw[extension] ($(\a)!-.5!(\b)$) -- ($(\a)!1.5!(\b)$);
  \draw[extension] ($(tie)!6!(ij)$) -- (tie) -- (up)  (tie) -- (down);
  \draw[line width=.75pt] (ej) -- (ei) -- (ek) -- cycle
                          (ij) -- (tie) -- (ik)  (tie) -- (jk);
  \foreach \p in {ei,ej,ek,ij,ik,jk,tie}
    \fill (\p) circle[radius=1.1pt];
  \node[right] at (ei) {$e_i$};
  \node[below,xshift=2pt] at (ej) {$e_j$};
  \node[below,xshift=-1pt] at (ek) {$e_k$};
  \node at (4.02,1.40) {$B^k$};

  % The path follows the left edge from x to p, then bends toward z.
  \coordinate (bar) at (barycentric cs:ei=1,ej=1,ek=1);
  \coordinate (x) at ($(ej)!.23!(ei)$);
  \coordinate (p) at ($(ej)!.55!(ei)$);
  \coordinate (u) at ($(ej)!.64!(ei)$);
  \coordinate (v) at (3.25,3.86);
  \coordinate (z) at ($(ek)!.43!(ei)$);

  % Apply the same contraction to the endpoints and both Bezier controls.
  \foreach \p in {x,p,u,v,z}
    \coordinate (\p-in) at ($(\p)!.5!(bar)$);

  \draw[black!25, line width=.35pt] (x-in) -- (bar) -- (z-in);
  \draw[black!70, densely dotted, line width=.65pt]
    (x) -- (x-in)  (z-in) -- (z);
  \draw[original,-stealth] (x) -- (p);
  \draw[original] (p) .. controls (u) and (v) ..
    node[pos=.53,above=2pt] {$\phi$} (z);
  \draw[contracted,-stealth] (x-in) -- (p-in);
  \draw[contracted] (p-in) .. controls (u-in) and (v-in) ..
    node[pos=.72,above=1pt,xshift=1pt] {$\tilde\phi$} (z-in);

  \foreach \p in {x,z}
    \fill[blue!70!black] (\p) circle[radius=1.5pt];
  \foreach \p in {x-in,z-in}
    \draw[red!70!black,fill=white,line width=.75pt] (\p) circle[radius=1.5pt];
  \fill (bar) circle[radius=1.2pt] node[below=1pt] {$x^*$};
  \node[left=2pt] at (x) {$x$};
  \node[right=3pt] at (z) {$z\in K$};
\end{tikzpicture}
\caption{Contraction toward the barycenter $x^*$ in Lemma~\ref{lem:general-recovery}. The dotted segments join $x$ to $\tilde\phi(0)$ and $\tilde\phi(T/2)$ to $z$.}
\label{fig2}
\end{figure}
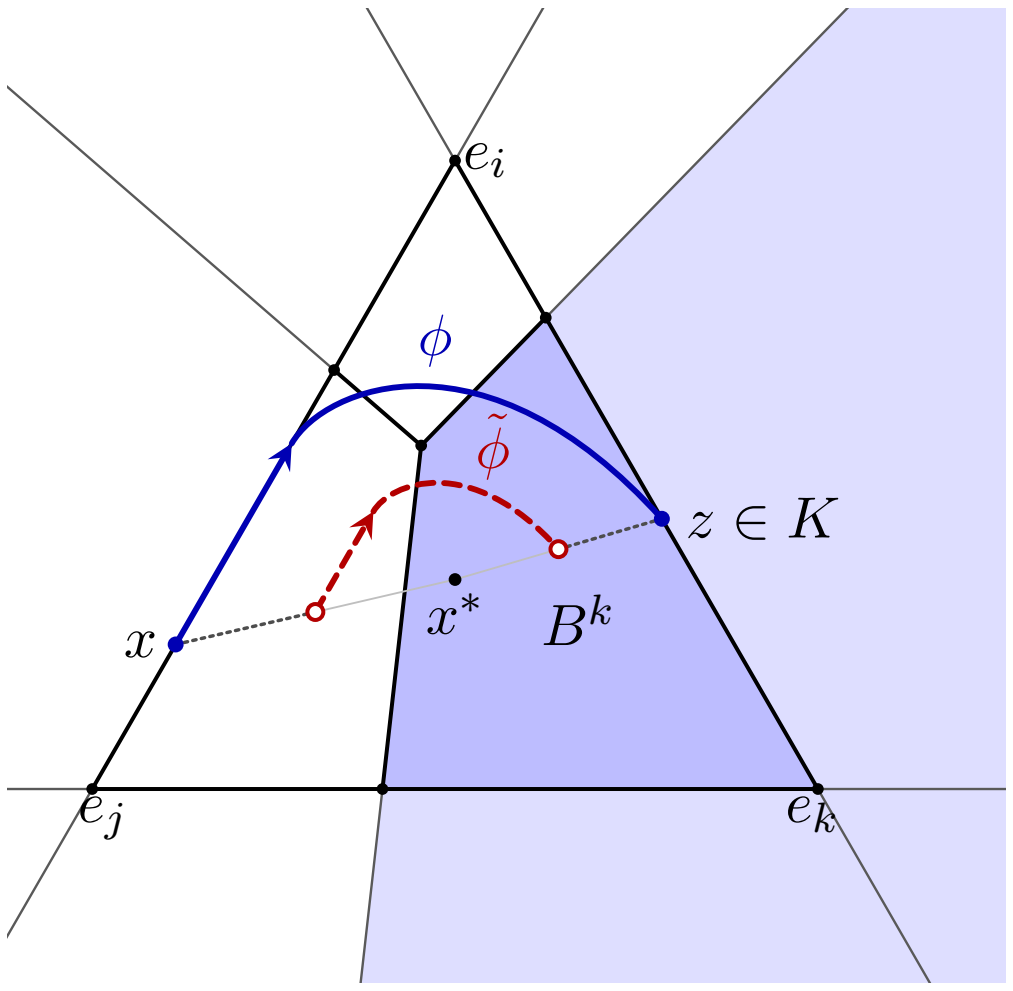

Clearly, $\frac12\|\dot{\tilde\phi}(s)\|_1=1$ for a.e. $s\in [0,(1-\del)T]$, and each of its coordinates is at least $\del/n$. 
See Figure \ref{fig2}.
At a unit speed velocity $v$, the probability matrix $\lambda_{ij}=[-v_i]_+[v_j]_+$ has mean $v$. 
Dropping the nonpositive terms $\eta\lambda_{ij}\log\lambda_{ij}$ from \eqref{eq:exit-entropy} and using  \eqref{eq:exit-uniform} to yield that, on the path $\tilde \phi$,
\[
 L^\eta(y,v)\le\cL(y,v)+e_\eta+\eta\log(n/\del).
\]
Use \eqref{eq:exit-transfer} to join $x$ to $\tilde \phi(0)$, and $\tilde \phi((1-\del)T)$ to $z$.
Integrate the above inequality, let $\eta\to0$, then  $\del\to0$ in this order to get
\[
\limsup_{\eta\to0}V_K^\eta(x)\le \int_0^T \cL(\phi(s),\dot \phi(s))\,ds.
\]
Taking the infimum over $\phi$ implies the desired result.
\end{proof}

\begin{proof}[Proof of Theorem~\ref{thm:general-exit}]
Let $b_1=0$.
For $j\ge2$, set
\[
 b_j(x)=
 \begin{cases}
[\ell_j(x)-e_\eta+\eta\log x_j]_+\qquad &x_j>0,\\
0 \qquad &x_j=0.
 \end{cases}
\]
Then, $b_j$ is continuous, $0\le b_j\le\ell_j$, and $b_j\le h_j^\eta$. 
Indeed, near $x_j=0$ the logarithm makes the positive part zero, and \eqref{eq:exit-uniform} gives $\ell_j-e_\eta\le c_j^\eta$. 

Let $W^\eta$ be the value function with the target $Z$ and the running cost $\sum_j b_j(x)[v_j]_+$. 
Lemma~\ref{lem:general-entropy-box} gives 
\[
0\le W^\eta\le V^\eta.
\]
Besides, $W^\eta\le V$ follows from $b_j\le\ell_j$. 
For $x\in X$, Lemma~\ref{lem:general-recovery} gives
\[
\limsup_{\eta\to0}V^\eta(x)\le V(x).
\] 
Hence, to get the desired result, it suffices to prove $W^\eta\to V$ uniformly.

Joining $x$ to $y$ along their segment costs at most $M\sum_j[y_j-x_j]_+=M\|x-y\|_1/2$. 
Hence, for $x,y\in X$,
\[
|V(x)-V(y)|\le M\|x-y\|_1/2.
\]
Fix $\delta>0$ and write $K_\delta=\{V\ge\delta\}$.
If $K_\delta$ is empty, $0\le V-W^\eta\le\delta$. 
Otherwise, this compact set lies in $\Omega$, so
\[
\alpha:=\min_{j\ge2}\min_{K_\delta}\ell_j>0.
\]
Let $\omega$ be a common modulus of continuity of the $\ell_j$. 
For $0<r<1$, let
\begin{align*}
 &(P_rx)_j=(x_j-r)_+\qquad \text{for }j\ge 2,\\
 &(P_rx)_1=1-\sum_{j\ge2}(P_rx)_j.  
\end{align*}

\begin{figure}[htbp]
\centering
\begin{tikzpicture}[
  x=8mm, y=8mm, line cap=round, line join=round,
  font=\small, every node/.style={inner sep=1.3pt},
  extension/.style={draw=black!65, line width=.45pt},
  cutoff line/.style={draw=black!65, densely dashed, line width=.55pt},
  map arrow/.style={draw=red!70!black, -stealth, line width=1.05pt}]

  % The reference simplex, with (i,j,k)=(2,3,1).
  \coordinate (e3) at (0,0);
  \coordinate (e1) at (6,0);
  \coordinate (e2) at (3,{3*sqrt(3)});
  \coordinate (tie) at (2.72,2.84);
  \coordinate (ij) at ($(e3)!{2/3}!(e2)$);
  \coordinate (ik) at ($(e2)!.25!(e1)$);
  \coordinate (jk) at ($(e3)!.40!(e1)$);
  \coordinate (up) at ($(tie)!5!(ik)$);
  \coordinate (down) at ($(tie)!2!(jk)$);

  \clip (-.70,-1.60) rectangle (7.55,6.45);
  \fill[blue!13] (tie) -- (up) -- (9,9) -- (9,-3) -- (down) -- cycle;
  \fill[blue!26] (tie) -- (ik) -- (e1) -- (jk) -- cycle;
  \foreach \a/\b in {e3/e2,e2/e1,e3/e1}
    \draw[extension] ($(\a)!-.5!(\b)$) -- ($(\a)!1.5!(\b)$);
  \draw[extension] ($(tie)!6!(ij)$) -- (tie) -- (up)  (tie) -- (down);
  \draw[line width=.75pt] (e3) -- (e2) -- (e1) -- cycle
                          (ij) -- (tie) -- (ik)  (tie) -- (jk);
  \foreach \p in {e1,e2,e3,ij,ik,jk,tie}
    \fill (\p) circle[radius=1.1pt];
  \node[right] at (e2) {$e_2$};
  \node[below,xshift=2pt] at (e3) {$e_3$};
  \node[below left=1pt] at (e1) {$e_1$};
  \node at (3.03,1.03) {$B^1$};

  % Thresholds x_2=r and x_3=r.
  \pgfmathsetmacro{\cutoff}{1/8}
  \draw[cutoff line] ($(e3)!\cutoff!(e2)$) --
    node[pos=.225,above=1pt] {$x_2=r$} ($(e1)!\cutoff!(e2)$);
  \draw[cutoff line] ($(e2)!\cutoff!(e3)$) node[above left] {$x_3=r$}
    -- ($(e1)!\cutoff!(e3)$);

  % One input in each of the four regions. Entries are name/x_2/x_3.
  \foreach \point/\xtwo/\xthree in
    {x/.375/.3125, bottom/.0625/.375, side/.5625/.0625, corner/.09375/.09375}{
    \pgfmathsetmacro{\xone}{1-\xtwo-\xthree}
    \pgfmathsetmacro{\ytwo}{max(\xtwo-\cutoff,0)}
    \pgfmathsetmacro{\ythree}{max(\xthree-\cutoff,0)}
    \pgfmathsetmacro{\yone}{1-\ytwo-\ythree}
    \coordinate (\point) at (barycentric cs:e1=\xone,e2=\xtwo,e3=\xthree);
    \coordinate (\point-out) at (barycentric cs:e1=\yone,e2=\ytwo,e3=\ythree);
    \fill[red!70!black] (\point) circle[radius=1.4pt];
    \draw[map arrow] (\point) -- (\point-out);
  }
  \node[above=1pt] at (x) {$x$};
  \node[below=1pt] at (x-out) {$P_r x$};
\end{tikzpicture}
\caption{The map $x\mapsto P_r x$.}
\label{fig3}
\end{figure}
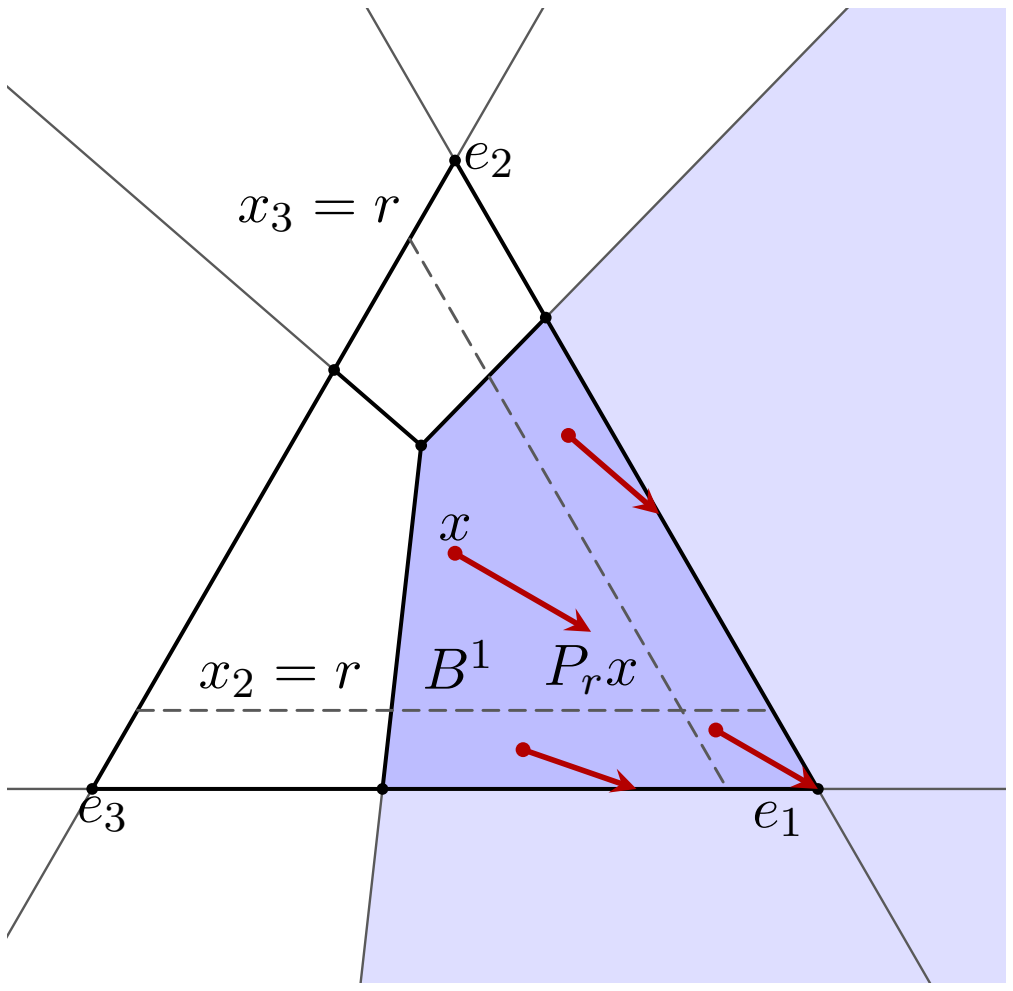

See Figure \ref{fig3}.
Then $\|P_rx-x\|_1\le d_r=2(n-1)r$. 
For $x\in K_\delta$, and $r$ small, $P_rx\in\Omega$ by compactness. 
If $x_j>r$ for all $j\ge2$, and $e_\eta+\eta|\log r|\le\alpha/2$, then $b_j(x)\ge\alpha/2$ and
\[
 \ell_j(P_rx)\le(1+\gamma)b_j(x),\qquad \text{where }
 \gamma=2\bigl(\omega(d_r)+e_\eta+\eta|\log r|\bigr)/\alpha.
\]
For an absolutely continuous $\phi$ in $K_\delta$, set $\psi=P_r\phi$.
See Figure \ref{fig4}.
Almost everywhere $\dot\psi_j=\dot\phi_j\mathbf1_{\{\phi_j>r\}}$ for $j\ge2$. 
Moreover, $\ell_1(\psi)=0$. 
Therefore,
\[
\cL(\psi,\dot\psi)\le(1+\gamma)\sum_jb_j(\phi)[\dot\phi_j]_+.
\]

\begin{figure}[htbp]
\centering
\begin{tikzpicture}[
  x=8mm, y=8mm, line cap=round, line join=round,
  font=\small, every node/.style={inner sep=1.3pt},
  extension/.style={draw=black!65, line width=.45pt},
  cutoff line/.style={draw=black!65, densely dashed, line width=.55pt},
  original/.style={blue!70!black, line width=1.1pt},
  projected/.style={red!70!black, densely dashed, line width=1.2pt}]

  % The reference simplex, with (i,j,k)=(2,3,1).
  \coordinate (e3) at (0,0);
  \coordinate (e1) at (6,0);
  \coordinate (e2) at (3,{3*sqrt(3)});
  \coordinate (tie) at (2.72,2.84);
  \coordinate (ij) at ($(e3)!{2/3}!(e2)$);
  \coordinate (ik) at ($(e2)!.25!(e1)$);
  \coordinate (jk) at ($(e3)!.40!(e1)$);
  \coordinate (up) at ($(tie)!5!(ik)$);
  \coordinate (down) at ($(tie)!2!(jk)$);

  \clip (-.70,-1.60) rectangle (7.55,6.45);
  \fill[blue!13] (tie) -- (up) -- (9,9) -- (9,-3) -- (down) -- cycle;
  \fill[blue!26] (tie) -- (ik) -- (e1) -- (jk) -- cycle;
  \foreach \a/\b in {e3/e2,e2/e1,e3/e1}
    \draw[extension] ($(\a)!-.5!(\b)$) -- ($(\a)!1.5!(\b)$);
  \draw[extension] ($(tie)!6!(ij)$) -- (tie) -- (up)  (tie) -- (down);
  \draw[line width=.75pt] (e3) -- (e2) -- (e1) -- cycle
                          (ij) -- (tie) -- (ik)  (tie) -- (jk);
  \foreach \p in {e1,e2,e3,ij,ik,jk,tie}
    \fill (\p) circle[radius=1.1pt];
  \node[right] at (e2) {$e_2$};
  \node[below,xshift=2pt] at (e3) {$e_3$};
  \node[below left=1pt] at (e1) {$e_1$};
  \node at (3.03,1.03) {$B^1$};

  % Thresholds x_2=r and x_3=r.
  \pgfmathsetmacro{\cutoff}{1/8}
  \draw[cutoff line] ($(e3)!\cutoff!(e2)$) --
    node[pos=.225,above=1pt] {$x_2=r$} ($(e1)!\cutoff!(e2)$);
  \draw[cutoff line] ($(e2)!\cutoff!(e3)$) node[above left] {$x_3=r$}
    -- ($(e1)!\cutoff!(e3)$);

  % Piecewise cubic phi. Each row gives a control point and its shares x_2,x_3.
  % The knots B and C are on x_2=r and x_3=r, respectively.
  \foreach \p/\xtwo/\xthree in {
    A/.06/.47,  U/.066/.42, V/.095/.37,  B/\cutoff/.31,
    W/.155/.25, Y/.245/.16, C/.32/\cutoff,
    L/.395/.09, M/.49/.06,  D/.565/.05}{
    \pgfmathsetmacro{\xone}{1-\xtwo-\xthree}
    \pgfmathsetmacro{\ytwo}{max(\xtwo-\cutoff,0)}
    \pgfmathsetmacro{\ythree}{max(\xthree-\cutoff,0)}
    \pgfmathsetmacro{\yone}{1-\ytwo-\ythree}
    \coordinate (\p) at (barycentric cs:e1=\xone,e2=\xtwo,e3=\xthree);
    \coordinate (\p-r) at (barycentric cs:e1=\yone,e2=\ytwo,e3=\ythree);
  }

  % P_r is affine on each of the three pieces, so the projected
  % control points give the exact curve psi(t)=P_r phi(t).
  \def\exitcurve#1{(A#1) .. controls (U#1) and (V#1) .. (B#1)
                        .. controls (W#1) and (Y#1) .. (C#1)
                        .. controls (L#1) and (M#1) .. (D#1)}
  \draw[black!60, densely dotted, line width=.55pt]
    (B) -- (B-r)  (C) -- (C-r);
  \draw[original,-stealth] \exitcurve{};
  \draw[projected,-stealth] \exitcurve{-r};

  \foreach \p in {A,B,C}
    \fill[blue!70!black] (\p) circle[radius=1.25pt];
  \foreach \p in {A-r,B-r,C-r}
    \draw[red!70!black,fill=white,line width=.7pt] (\p) circle[radius=1.3pt];

  \node[left=2pt] at (A) {$x$};
  \node[below=2pt] at (A-r) {$P_r x$};
  \node[above left=1pt,text=blue!70!black] at (D) {$\phi$};
  \node[right=2pt,text=red!70!black] at (D-r) {$\psi$};
\end{tikzpicture}
\caption{A path $\phi$ and its image $\psi=P_r\phi$. The image $\psi$ follows $x_2=0$,
enters the interior of $X$, and then follows $x_3=0$.}
\label{fig4}
\end{figure}
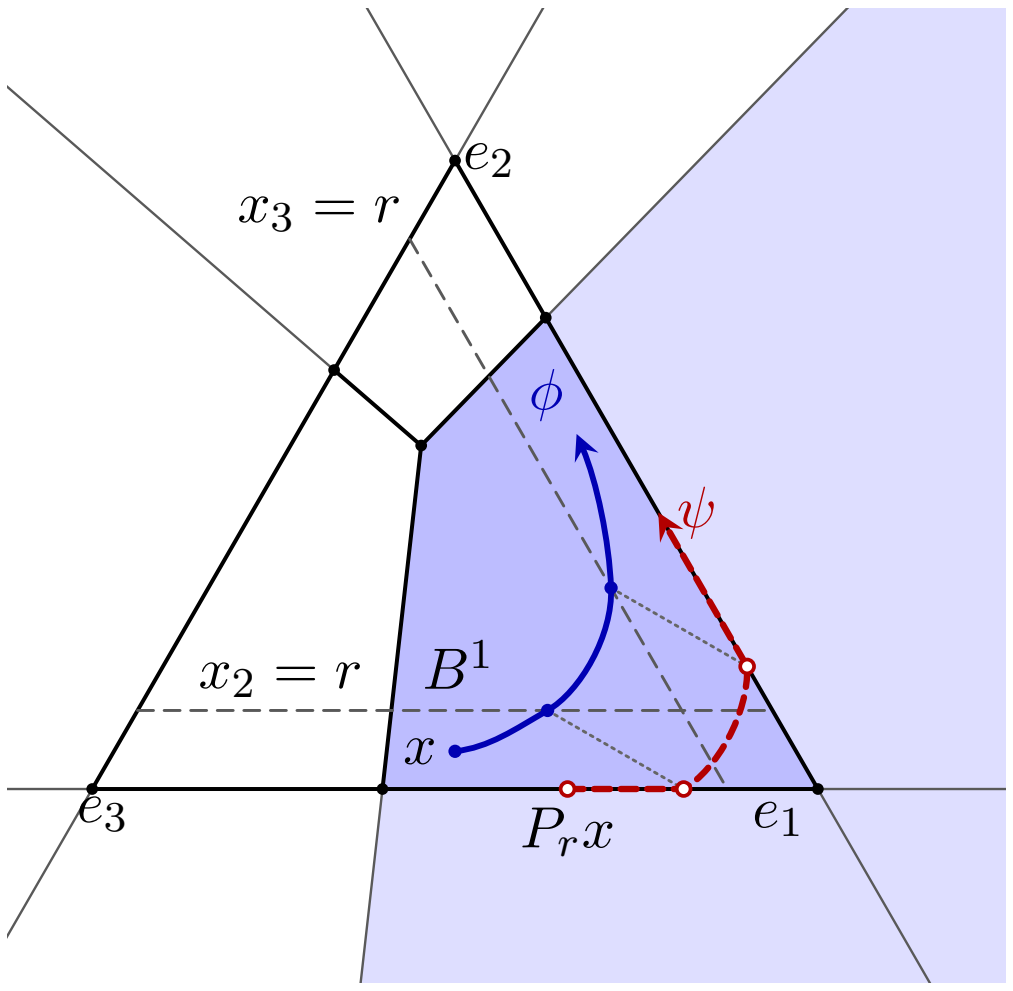

For $V(x)>\delta$, let $\phi$ be an $\epsilon$-optimal path for $W^\eta(x)$. Since $\phi$ ends on $Z$ and $V$ is continuous and zero there, there is a first time $\tau$ such that $V(\phi(\tau))=\delta$. 
Up to $\tau$, the path stays in $K_\delta$.
We have 
\[
V(x)\le V(P_rx)+L_Vd_r, \qquad V(P_r\phi(\tau))\le\delta+L_Vd_r.
\]
Applying the dynamic programming for $V$ between these endpoints and integrating the preceding cost estimate gives
\[
 V(x)\le 2L_V d_r+\delta+(1+\gamma)(W^\eta(x)+\epsilon).
\]
For $V(x)\le\delta$, then $0 \le V(x)-W^\eta(x)\le\delta$.
Let $\epsilon\to0$, choose $r=\sqrt\eta$, then send $\eta\to0$ and $\delta\to0$ in this order. 
Boundedness of $W^\eta\le V$ gives $\|V-W^\eta\|_\infty\to0$.

The proof is complete.
\end{proof}

\begin{corollary}[Logit choice]\label{cor:logit-exit}
Let $F:X\to\R^n$ be continuous, and let the revising agent choose according to the logit protocol
\[
 \sigma_j^\eta(\pi)=\frac{\exp(\pi_j/\eta)}{\sum_{k=1}^n\exp(\pi_k/\eta)}.
\]
For each $i$ such that $Z_i:=\bigcup_{j\ne i}B^j$ is nonempty, $V_{Z_i}^\eta$ converges uniformly on $X$ to $V_{Z_i}$.
In particular, in every strict matrix coordination game and every dimension $n\ge2$, this holds with $Z_i=\overline{X\setminus B^i}$ and gives convergence of the exit cost at the pure Nash equilibrium $e_i$.
\end{corollary}

\begin{proof}
Put $m(\pi)=\max_k\pi_k$ and $\Upsilon_j(\pi)=m(\pi)-\pi_j$.
Factoring $\exp(m(\pi)/\eta)$ out of the logit denominator gives
\[
 -\eta\log\sigma_j^\eta(\pi)-\Upsilon_j(\pi)
   =\eta\log\sum_{k=1}^n\exp\big((\pi_k-m(\pi))/\eta\big).
\]
As $0<\exp\big((\pi_k-m(\pi))/\eta\big) \le 1$ and $\exp\big((\pi_k-m(\pi))/\eta\big)=1$ when $\pi_k=m(\pi)$, $1\le \sum_{k=1}^n\exp\big((\pi_k-m(\pi))/\eta\big)\le n$.
Thus,
\[
|-\eta\log\sigma_j^\eta(\pi)-\Upsilon_j(\pi)| \le \eta \log n \to 0 \qquad \text{as } \eta\to 0.
\]
The functions $\ell_j=\Upsilon_j\circ F$ are continuous and vanish exactly on $B^j$. 
Theorem~\ref{thm:general-exit}, with the strategies relabeled, gives the desired convergence.

Suppose now $F(x)=Ax$ with $A^a_a>A^b_a$ for all distinct $a,b$.
The set $Z_i$ is closed, contains $X\setminus B^i$, and contains $e_j$ for every $j\ne i$.
If $x\in Z_i\cap B^i$, take $j\ne i$ with $F_j(x)=F_i(x)=\max_kF_k(x)$.
At $x_s=(1-s)x+s e_j$ for $0<s\le1$, affinity gives
\[
 F_j(x_s)-F_i(x_s)=s(A^j_j-A^i_j)>0 .
\]
Hence $x_s\in X\setminus B^i$ and $x_s\to x$ as $s\to0$.
Thus, $Z_i=\overline{X\setminus B^i}$. 
The uniform convergence applies in particular at $e_i$.
\end{proof}

In the notation of \cite[Question~1.5]{Tran}, the zero-noise target value in this corollary is the maximal Lipschitz function $w$ on $X$ with $w=0$ on $Z_i$ and $H(x,-Dw)\le0$ almost everywhere in $X^\circ$, by \cite[Theorem~2]{STA}. 
Here,
\[
 H(x,p)=\max_{a,b}\{p_b-p_a-\ell_b(x)\}.
\]
Together with the finite-noise maximality in Theorem~\ref{thm:general-exit}, this gives the convergence of the two maximal subsolutions on the full simplex, which answers positively \cite[Question~1.5]{Tran}.

\begin{corollary}\label{cor:general-rum}
The conclusion of Theorem~\ref{thm:general-exit} also holds for the additive random-utility models in \cite[Examples 4--5]{SS} under the assumptions there. 
For averaged shocks, the noise levels are $\eta=1/m$.
\end{corollary}

\begin{proof}
A finite-noise choice probability in an additive random-utility model is nondecreasing in its own payoff and nonincreasing in every competing payoff. 
After reversing the own-payoff coordinate, the functions $-\eta\log\sigma_j^\eta$ are coordinatewise nondecreasing. 
Pointwise convergence of such functions to a continuous limit is uniform on compact boxes. 
For averaged shocks, the same proof applies along $\eta=1/m$.
\end{proof}

\section{A sharp criterion for all source and target sets}
\label{sec:envelope}

\subsection{A sharp criterion for all source and target sets}
Recall 
\[
    D^\eta(x,y) = \inf_{\substack{\phi\in\AC([0,t],X),\,t>0\\\phi(0)=x,\, \phi(t)=y}} \int_0^t L^\eta(\phi(s),\dot \phi(s))\,ds,
\]
\[
    D(x,y) =\inf_{\substack{\phi\in\AC([0,t],X),\,t>0\\\phi(0)=x,\, \phi(t)=y}} \int_0^t \cL(\phi(s),\dot \phi(s))\,ds.
\]
For $\del>0$, set $\cL_\del(x,v):=\sum_{j=1}^n(\ell_j(x)-\del)_+[v_j]_+ $ and
\[
    D_\del(x,y) :=\inf_{\substack{\phi\in\AC([0,t],X),\,t>0\\\phi(0)=x,\, \phi(t)=y}} \int_0^t \cL_\del(\phi(s),\dot \phi(s))\,ds.
\]
Let
\[
 D_*(x,y):=\lim_{\delta\to0}D_\delta(x,y).
\]
The limit exists by monotonicity and is at most $D$.
All $D_\delta$, $D$, and $D_*$ are Lipschitz.
In particular, $D_\delta\to D_*$ uniformly and $D_* \le D$.

\begin{theorem}\label{thm:envelope}
Assume {\rm(U3)} and \eqref{eq:exit-uniform}.
Then,
\[
 \lim_{\eta\to0}\sup_{x,y}(D_*(x,y)-D^\eta(x,y))_+=0,
 \qquad
 \lim_{\eta\to0}\sup_{x,y}(D^\eta(x,y)-D(x,y))_+=0 .
\]
Hence,
\[
 \begin{gathered}
 \displaystyle\lim_{\eta\to0}\|D^\eta-D\|_{L^\infty(X\times X)}=0\\
 \text{for every protocol satisfying \eqref{eq:exit-uniform} with these rates}
 \end{gathered}
 \qquad\Longleftrightarrow\quad D=D_*.
\]
\end{theorem}
\begin{proof}
The upper bound follows from the proof of Lemma \ref{lem:general-recovery} and \eqref{eq:exit-transfer}.

For the lower bound, fix $\delta>0$.
Choose a Lipschitz partition of unity $\beta=(\beta_1,\ldots,\beta_n)$ on $X$ with $\operatorname{supp}\beta_j\subset\{\ell_j<\delta/3\}$.
These sets cover $X$ because $\min_j\ell_j=0$.
For $0<r<1/n$, put
\begin{align*}
 & z_j=(x_j-r)_+,\qquad s(x)=1-\sum_jz_j,\\
 &(P_rx)_j=z_j+s(x)\beta_j(x).   
\end{align*}
We have $P_r$ maps $X$ to $X$ and 
\[
\|P_rx-x\|_1\le \sum_j (x_j-z_j) + s(x) = 2\sum_j (x_j-z_j)  \le 2nr.
\]
Let $\omega$ be a common modulus of the $\ell_j$ and take $r=\sqrt\eta$ for small $\eta$, so that
\[
 \omega(2nr)+e_\eta+\eta|\log r|<\delta/2.
\]
If $\ell_j(P_rx)>\delta$, then $\beta_j$ vanishes in a neighborhood of $x$.
Along a path $\phi$, coordinate $j$ of $P_r\phi$ therefore has derivative $\dot\phi_j\mathbf1_{\{\phi_j>r\}}$ there almost everywhere.
For $x_j>r$, we have
\[
 (\ell_j(P_rx)-\delta)_+
 \le [c_j^\eta(x)+\eta\log x_j]_+ .
\]
If the left side is zero, no estimate on the $j$-th velocity is needed. 
Thanks to Lemma~\ref{lem:general-entropy-box},
\[
 \int\sum_j (\ell_j(P_r\phi)-\delta)_+
       [\tfrac d{dt}(P_r\phi)_j]_+\,dt
 \ \le\int L^\eta(\phi,\dot\phi)\,dt.
\]
Joining the two displaced endpoints by transfers costs at most $2Mnr$ in total for the $D_\delta$ problem.
Hence,
\[
D_\delta\le D^\eta+2Mnr.
\]
Send $\eta$ and then $\delta$ to zero to get 
\[
\lim_{\eta\to0}\sup_{x,y}(D_*(x,y)-D^\eta(x,y))_+=0.
\]
Thus, if $D=D_*$, then 
\[
\lim_{\eta \to 0}\|D^\eta-D\|_{L^\infty(X\times X)} = 0.
\]

For necessity, suppose $D_*(a,b)<D(a,b)$ for some $a,b\in X$.
Let 
\[
q_j^{\eta,\delta}=\frac{\exp(-[\ell_j-\delta]_+/\eta)}{\sum_k \exp(-[\ell_k-\delta]_+/\eta)}.
\]
For fixed $\delta$, the recovery argument in Lemma~\ref{lem:general-recovery} gives $\limsup_{\eta\to0}D^{\eta,\delta}(a,b)\le D_\delta(a,b)$ for the corresponding cost.
Choosing $\delta=\delta(\eta)\to0$ sufficiently slowly gives 
\[
\limsup_{\eta\to0}D^{\eta,\delta(\eta)}(a,b)\le D_*(a,b).
\]
We have
\[
 |-\eta\log q_j^{\eta,\del(\eta)}(x)-\ell_j(x)|\le \delta(\eta)+\eta\log n \to 0 \qquad \text{as } \eta \to 0,
\]
which shows that \eqref{eq:exit-uniform} holds.
Let $\tilde D^\eta = D^{\eta,\delta(\eta)}$ and $\tilde q_j^{\eta}=q_j^{\eta,\del(\eta)}$, we get 
\[
\limsup_{\eta\to0}\tilde D^{\eta}(a,b)\le D_*(a,b)< D(a,b).
\]
The proof is complete.

\end{proof}

\subsection{Three-action affine coordination games}
\label{sec:three-all-targets}
Let $X=\{x\in[0,1]^3:x_1+x_2+x_3=1\}$. 
Every affine payoff map on $X$ has the form $F(x)=Ax$, with $A^i_j=F_i(e_j)$.
We call it a \emph{strict three-action affine coordination game} if action $i$ is the unique best response at $e_i$ for each $i$, or equivalently,
\[
 A^i_i>A^j_i \qquad\text{for all }i\ne j .
\]

\begin{theorem}\label{thm:every-three}
The identity $D=D_*$ holds on $X\times X$ for every strict three-action affine coordination game $F(x)=Ax$, assuming \eqref{ass:rate-continuity}--\eqref{ass:rate-zero} for the unlikelihood.
\end{theorem}
\begin{proof}
Fix $x$ and set $U(z)=D(x,z)$. 

On a tie segment $T=B^i\cap B^j$, $z_k$ parametrizes the tie point $p(z_k)\in T$ affinely, since $F_i-F_j$ has opposite signs at $e_i,e_j$.
Along $T$, only increases in $z_k$ incur a cost.
Moving from $p(z_k)$ into either adjacent cell $B^i$ or $B^j$ at fixed $z_k$ is free, since the gaining action is best throughout. 
Hence
\[
\begin{cases}
 0\le (U\circ p)'\le \ell_k\circ p \qquad\text{a.e.},\\
U(z)\le U(p(z_k)).
\end{cases}
\]

Fix $\epsilon>0$. 
Trim length $\epsilon$ from each end of the tie segments, treating isolated and triple ties as endpoints. 
There are finitely many such points, since a line of triple ties would allow at most two strict winners. 
Divide the retained segments into $O(1/h)$ intervals $I$ of length at most $h$. 
On the $B^i$ side take the strip
\[
 z_k\in I,\qquad a\le z_j\le p_j(z_k),\qquad a=\min_I p_j-2h,
\]
and interchange $i,j$ on the other side. 
For small $h$, $\ell_k$ is bounded below on these strips.
See Figure \ref{fig:three-tie-strips}.

\begin{figure}[htbp]
\centering
\begin{tikzpicture}[
  x=9.4mm, y=9.4mm, line cap=round, line join=round,
  font=\small, every node/.style={inner sep=1.3pt},
  extension/.style={draw=black!65,line width=.45pt},
  strip i/.style={fill=stripIfill,draw=stripIedge,line width=.30pt},
  strip j/.style={fill=stripJfill,draw=stripJedge,line width=.30pt},
  strip k/.style={fill=stripKfill,draw=stripKedge,line width=.30pt}]
  \definecolor{stripIfill}{RGB}{248,198,178}
  \definecolor{stripJfill}{RGB}{170,213,195}
  \definecolor{stripKfill}{RGB}{137,169,233}
  \definecolor{stripIedge}{RGB}{164,94,72}
  \definecolor{stripJedge}{RGB}{69,121,101}
  \definecolor{stripKedge}{RGB}{66,92,151}

  % Barycentric coordinates of x* in the canonical simplex.
  \pgfmathsetmacro{\stari}{2.84/(3*sqrt(3))}
  \pgfmathsetmacro{\stark}{(2.72-3*\stari)/6}
  \pgfmathsetmacro{\starj}{1-\stari-\stark}
  \def\striptrim{.052} \def\striph{.023}
  \def\focusindex{3}

  % On the tie between u and v, q=z_w and p_u(q)=p_u(0)+slope*q.
  \def\pairsetup#1#2#3#4{%
    \def\uname{#1}\def\vname{#2}\def\wname{#3}
    \pgfmathsetmacro{\puzero}{#4}
    \pgfmathsetmacro{\qmax}{\csname star#3\endcsname}
    \pgfmathsetmacro{\slopeu}{(\csname star#1\endcsname-\puzero)/\qmax}
    \pgfmathtruncatemacro{\parts}{ceil((\qmax-2*\striptrim)/\striph)}
    \pgfmathsetmacro{\qstep}{(\qmax-2*\striptrim)/\parts}}
  \def\setinterval#1{%
    \pgfmathsetmacro{\qlo}{\striptrim+(#1-1)*\qstep}
    \pgfmathsetmacro{\qhi}{\striptrim+#1*\qstep}
    \pgfmathsetmacro{\ulo}{\puzero+\slopeu*\qlo}
    \pgfmathsetmacro{\uhi}{\puzero+\slopeu*\qhi}
    \pgfmathsetmacro{\vlo}{1-\qlo-\ulo}
    \pgfmathsetmacro{\vhi}{1-\qhi-\uhi}
    \pgfmathsetmacro{\stripA}{min(\vlo,\vhi)-2*\striph}
    \pgfmathsetmacro{\stripB}{min(\ulo,\uhi)-2*\striph}}
  % Point with z_u=#2, z_w=#3, and z_v=1-z_u-z_w.
  \def\stripvertex#1#2#3{%
    \coordinate (#1) at (barycentric cs:e\uname={#2},%
      e\vname={1-(#2)-(#3)},e\wname={#3});}
  \def\drawpair#1#2#3#4#5{%
    \pairsetup{#1}{#2}{#3}{#4}
    \foreach \m in {1,...,\parts}{
      \setinterval{\m}
      \stripvertex{T0}{\ulo}{\qlo}       \stripvertex{T1}{\uhi}{\qhi}
      \stripvertex{A0}{1-\qlo-\stripA}{\qlo}
      \stripvertex{A1}{1-\qhi-\stripA}{\qhi}
      \stripvertex{B0}{\stripB}{\qlo}    \stripvertex{B1}{\stripB}{\qhi}
      \path[strip #1] (T0) -- (A0) -- (A1) -- (T1) -- cycle;
      \path[strip #2] (T0) -- (B0) -- (B1) -- (T1) -- cycle;
      \ifnum\m=#5\relax
        \foreach \corner in {A0,A1,B0,B1}
          \coordinate (focus-\corner) at (\corner);
      \fi}}

  \begin{scope}
    \coordinate (ej) at (0,0);
    \coordinate (ek) at (6,0);
    \coordinate (ei) at (3,{3*sqrt(3)});
    \coordinate (s) at (2.72,2.84);
    \coordinate (ij) at ($(ej)!{2/3}!(ei)$);
    \coordinate (ik) at ($(ei)!.25!(ek)$);
    \coordinate (jk) at ($(ej)!.40!(ek)$);
    \coordinate (up) at ($(s)!5!(ik)$);
    \coordinate (down) at ($(s)!2!(jk)$);
    \clip (-.70,-1.60) rectangle (7.55,6.45);
    \fill[blue!13] (s) -- (up) -- (9,9) -- (9,-3) -- (down) -- cycle;
    \fill[blue!26] (s) -- (ik) -- (ek) -- (jk) -- cycle;
    \foreach \a/\b in {ej/ei,ei/ek,ej/ek}
      \draw[extension] ($(\a)!-.5!(\b)$) -- ($(\a)!1.5!(\b)$);
    \draw[extension] ($(s)!6!(ij)$) -- (s) -- (up)  (s) -- (down);

    % All intervals on the three trimmed tie segments.
    \drawpair{i}{j}{k}{2/3}{\focusindex}
    \drawpair{i}{k}{j}{.75}{0}
    \drawpair{j}{k}{i}{.60}{0}
    \draw[line width=.7pt] (ej) -- (ei) -- (ek) -- cycle
                           (ij) -- (s) -- (ik)  (s) -- (jk);
    \draw[line width=.62pt]
      (focus-A0) -- (focus-A1) -- (focus-B1) -- (focus-B0) -- cycle;
    \foreach \p in {ei,ej,ek,ij,ik,jk,s}
      \fill (\p) circle[radius=1.1pt];
    \node[right] at (ei) {$e_i$};
    \node[below,xshift=2pt] at (ej) {$e_j$};
    \node[below,xshift=-1pt] at (ek) {$e_k$};
    \draw[black!65,densely dotted,line width=.4pt] (s) -- (3.05,2.62);
    \node[right=1pt] at (3.03,2.53) {$x^*$};
    \node at (3,4.22) {$B^i$};
    \node at (1.45,1.30) {$B^j$};
    \node at (4.02,1.40) {$B^k$};
  \end{scope}

  % The outlined pair in (q,z_j) coordinates. Its lower edge is z_j=a.
  \begin{scope}[shift={(8.28,.27)}]
    \pairsetup{i}{j}{k}{2/3} \setinterval{\focusindex}
    \def\xlo{.60} \def\xhi{4.10} \def\base{.90} \def\yscaleplot{33}
    \pgfmathsetmacro{\tieL}{\base+\yscaleplot*(\vlo-\stripA)}
    \pgfmathsetmacro{\tieR}{\base+\yscaleplot*(\vhi-\stripA)}
    \pgfmathsetmacro{\topL}{\base+\yscaleplot*(1-\qlo-\stripB-\stripA)}
    \pgfmathsetmacro{\topR}{\base+\yscaleplot*(1-\qhi-\stripB-\stripA)}
    \coordinate (P0) at (\xlo,\tieL);  \coordinate (P1) at (\xhi,\tieR);
    \coordinate (L0) at (\xlo,\base);  \coordinate (L1) at (\xhi,\base);
    \coordinate (H0) at (\xlo,\topL);  \coordinate (H1) at (\xhi,\topR);
    \path[strip i] (L0) -- (L1) -- (P1) -- (P0) -- cycle;
    \path[strip j] (P0) -- (P1) -- (H1) -- (H0) -- cycle;
    \draw[black!75,line width=.5pt] (L0) -- (H0) -- (H1) -- (L1) -- cycle;
    \draw[line width=.75pt] (P0) -- (P1);
    \draw[black!55,densely dashed,line width=.4pt]
      ($(L0)!.55!(L1)$) -- ($(H0)!.55!(H1)$);
    \coordinate (pq) at ($(P0)!.55!(P1)$);
    \fill (pq) circle[radius=1.1pt] node[above right=1pt] {$p(q)$};
    \node at (1.36,{(\base+\tieL)/2}) {$B^i$};
    \node at (1.36,{(\tieL+\topL)/2-.07}) {$B^j$};
    \path (L0) -- node[pos=.75,below=2pt] {$z_j=a$} (L1);
    \path (H0) -- node[pos=.65,above=2pt] {$z_i=b$} (H1);

    \draw[->,>=stealth,line width=.45pt] (0,.14) -- (0,5.05) node[above] {$z_j$};
    \draw[->,>=stealth,line width=.45pt] (0,.14) -- (5.52,.14) node[right=2pt] {$q=z_k$};
    \foreach \t/\lab in {\xlo/q_0,2.525/q,\xhi/q_1}{
      \draw[black!52,densely dotted,line width=.35pt] (\t,.14) -- (\t,\base);
      \draw (\t,.20) -- (\t,.08) node[below=1pt] {$\lab$};
    }
    \draw[black!65,line width=.4pt]
      (\xlo,-.53) -- (\xlo,-.64) -- (\xhi,-.64) -- (\xhi,-.53);
    \node[below] at (2.35,-.64) {$I$};
    \foreach \height in {\base,\tieR,\topR}
      \draw[black!55,line width=.35pt] (\xhi,\height) -- (4.54,\height);
    \foreach \lo/\hi in {\base/\tieR,\tieR/\topR}
      \draw[<->,>=stealth,black!75,line width=.4pt]
        (4.43,\lo) -- node[right=1pt,text=black] {$2h$} (4.43,\hi);
  \end{scope}
\end{tikzpicture}
\caption{Strips along the three trimmed tie segments. The outlined pair is
shown at right for $q=z_k\in I=[q_0,q_1]$.}
\label{fig:three-tie-strips}
\end{figure}
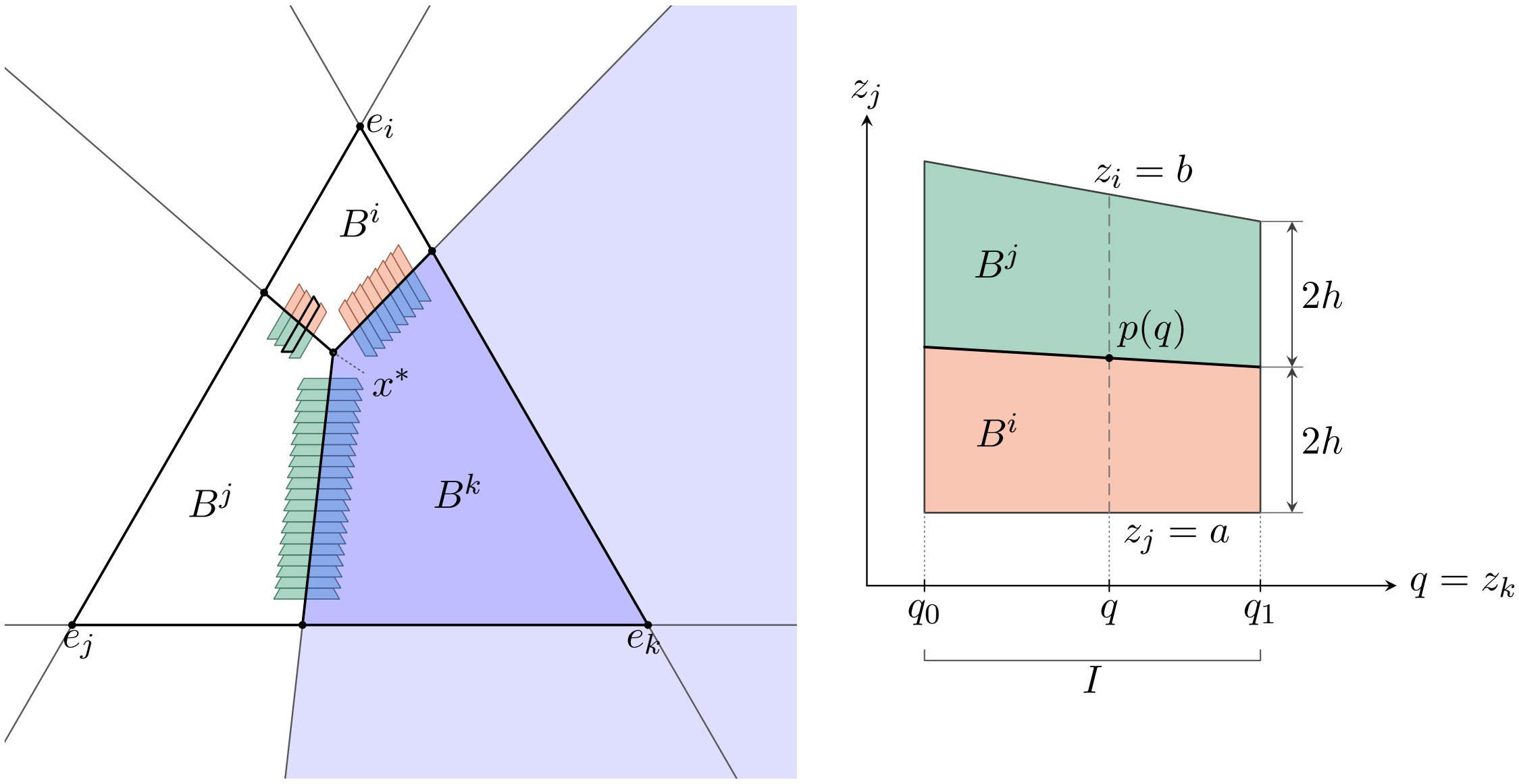

Let $J$ be the union of the ranges of $U$ on the $2\epsilon$-balls about the endpoints and on the strip ends at fixed $z_k$. 
The balls contribute $O(\epsilon)$ by Lipschitz continuity. 
Each strip end contributes $o(h)$ uniformly, since only $i,j$ exchange mass over length $O(h)$ and $\ell_i=\ell_j=0$ on $T$. 
Thus,
\[
 u(z)=\int_0^{U(z)}\mathbf{1}_{\{s\notin J\}}\,ds
\]
is constant on each of these sets, satisfies the same action bounds as $U$, and differs from $U$ by $O(\epsilon)+o_h(1)$ uniformly.

Set $w=u$ outside the strips. 
On the displayed strip, let
\[
 w(z)=\min\bigl\{u(p(z_k)),\,u(z)+\lambda\min\{h,z_j-a\}\bigr\},
\]
and use the symmetric formula on the other side. The formulas agree on their boundaries. 
Near $T$, $w(z)=u(p(z_k))$, and its increase along a path is bounded by
\[
 \ell_k(p(q))[\dot q]_+\le (1+\epsilon)\cL_\delta(z,\dot z)
\]
for $h$, then $\delta$, sufficiently small. 
The added term in the second branch $u(z)+\lambda\min\{h,z_j-a\}$ varies only where $z_j\le a+h$, a positive distance from $T$. 
Choose $0<\lambda\le1$ so that $\lambda\le\epsilon(\ell_j-\delta)_+$ there for all small $\delta$.
On the endpoint balls, $u$ is constant. 
Outside them, the branch involving $u(z)$ stays a positive distance from all ties at fixed $h,\lambda$, so $\cL\le(1+\epsilon)\cL_\delta$ there for small $\delta$.

Integrating along paths and taking the infimum gives
\[
 w(y)-w(x)\le(1+2\epsilon)D_\delta(x,y).
\]
Since $0\le w-u\le\lambda h$, sending $\delta$, then $h$, then
$\epsilon$ to zero yields $D(x,y)\le D_*(x,y)$. 

The proof is complete.
\end{proof}

\section{Proof of Theorem~\ref{thm:intro-stationary}}\label{sec:stationary-proof}

\begin{proof}
We divide the proof into several steps.

\smallskip

\noindent {\it Step 1.}
Write $\alpha=\eta/N$, $P=P^{N,\eta}$, $\mu=\mu^{N,\eta}$, and $M=\max_j\|\ell_j\|_\infty$.
By \eqref{eq:clever-convergence} and uniform convergence in {\rm(U1)},
\[
 d_\eta:=\max_{z\in X^N,\,i:z_i>0,\,j}|-\eta\log\sigma_j^\eta(\pi_i^N(z))-\ell_j(z)|\longrightarrow0 .
\]
Write $d=d_\eta$ if there is no confusion.

Fix $u,v\in X^N$ and start at $z=u$. 
If $z\ne v$, choose $i,j$ with $z_i>v_i$ and $z_j<v_j$. 
Transfer one agent at a time from $i$ to $j$, replacing $z$ by $z+(e_j-e_i)/N$, until $z_i=v_i$ or $z_j=v_j$.
These moves form one block. 
At most two coordinates still differ from their targets, so one further block suffices. 
Each move decreases $\|z-v\|_1$ by $2/N$. 
Thus, the resulting path $\gamma=(z_0,\ldots,z_m)$ has $m=N\|u-v\|_1/2$ moves. 
See Figure \ref{fig:stationary-two-blocks}.
In a block of $l$ moves, the successive donor shares are at least $l/N,(l-1)/N,\ldots,1/N$, so their product is at least $l!/N^l\ge e^{-N}$. 
Since there are at most two blocks and $\sigma_j^\eta(\pi_i^N(z))\ge e^{-(M+d)/\eta}$ at each move, stationarity gives
\[
 \mu(v)\ge \mu(u)\prod_{k=0}^{m-1}P(z_k,z_{k+1})
 \ge \mu(u)\exp\!\left(-2N-\frac{m(M+d)}{\eta}\right).
\]
Taking logarithms, multiplying by $-\eta/N$, and interchanging $u,v$ yields
\begin{equation}\label{eq:stationary-grid}
 |I_{N,\eta}(u)-I_{N,\eta}(v)|
 \le (M+d)\frac{\|u-v\|_1}{2}+2\eta .
\end{equation}
Since $0\le\min_{X^N}I_{N,\eta}\le\alpha\log|X^N|\to0$, every joint sequence has a subsequence converging uniformly on the grids to a Lipschitz function $J$ with $\min_X J=0$. 
Fix such a convergent subsequence.

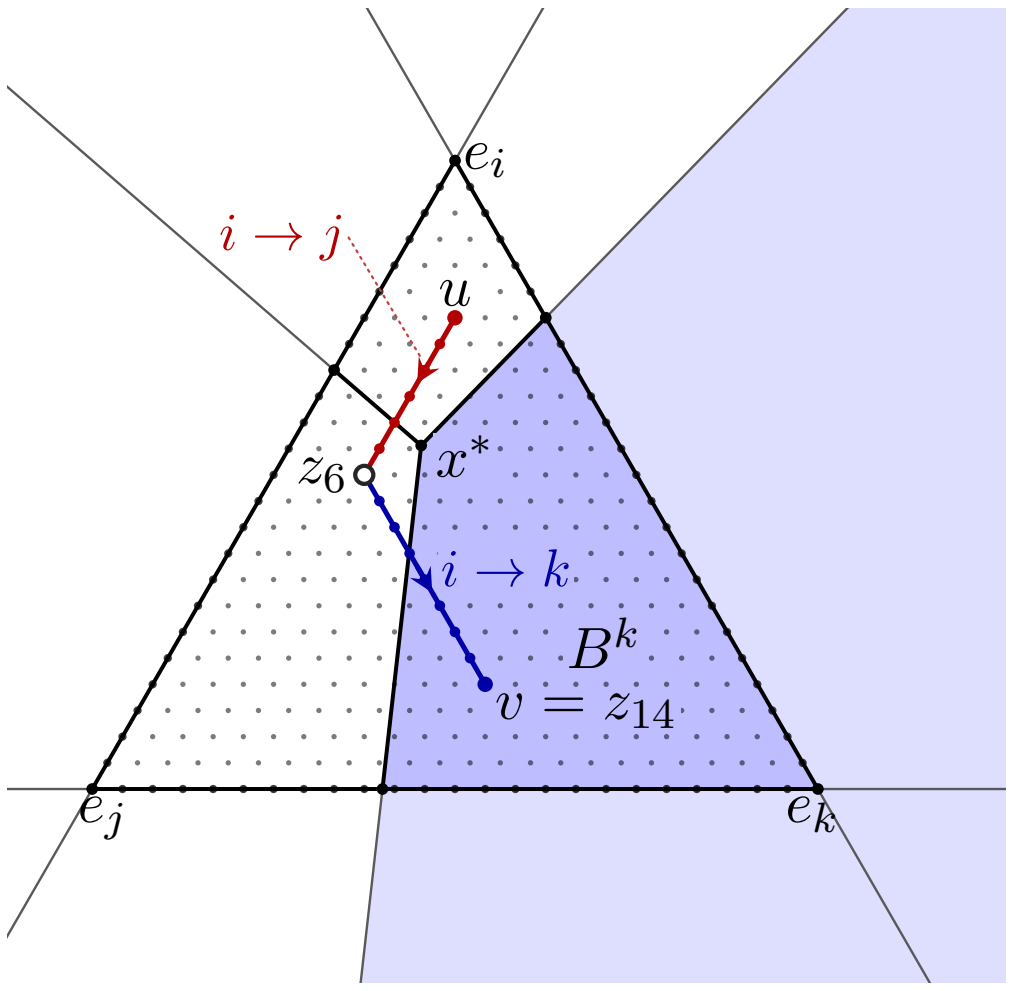
\begin{figure}[htbp]
\centering
\begin{tikzpicture}[
  x=8mm, y=8mm, line cap=round, line join=round,
  font=\small, every node/.style={inner sep=1.3pt},
  extension/.style={draw=black!65, line width=.45pt},
  transfer/.style={line width=.95pt},
  block label/.style={font=\footnotesize,inner sep=.5pt}]
  \colorlet{firstblock}{red!70!black}
  \colorlet{secondblock}{blue!65!black}

  \coordinate (ej) at (0,0);
  \coordinate (ek) at (6,0);
  \coordinate (ei) at (3,{3*sqrt(3)});
  \coordinate (s)  at (2.72,2.84);
  \coordinate (ij) at ($(ej)!{2/3}!(ei)$);
  \coordinate (ik) at ($(ei)!.25!(ek)$);
  \coordinate (jk) at ($(ej)!.40!(ek)$);
  \coordinate (up)   at ($(s)!5!(ik)$);
  \coordinate (down) at ($(s)!2!(jk)$);

  \clip (-.70,-1.60) rectangle (7.55,6.45);
  \fill[blue!13] (s) -- (up) -- (9,9) -- (9,-3) -- (down) -- cycle;
  \fill[blue!26] (s) -- (ik) -- (ek) -- (jk) -- cycle;

  % v-a-b is the state with counts (N-a-b,a,b) in the order (i,j,k).
  \def\populationN{24}
  \foreach \jcount in {0,...,\populationN}{
    \pgfmathtruncatemacro{\lastK}{\populationN-\jcount}
    \foreach \kcount in {0,...,\lastK}{
      \pgfmathtruncatemacro{\icount}{\lastK-\kcount}
      \fill[black,opacity=.52]
        (barycentric cs:ei=\icount,ej=\jcount,ek=\kcount)
        coordinate (v-\jcount-\kcount) circle[radius=.50pt];
    }
  }

  \foreach \a/\b in {ej/ei,ei/ek,ej/ek}
    \draw[extension] ($(\a)!-.5!(\b)$) -- ($(\a)!1.5!(\b)$);
  \draw[extension] ($(s)!6!(ij)$) -- (s) -- (up)  (s) -- (down);
  \draw[line width=.75pt] (ej) -- (ei) -- (ek) -- cycle
                          (ij) -- (s) -- (ik)  (s) -- (jk);
  \foreach \a in {0,...,\populationN}{
    \pgfmathtruncatemacro{\b}{\populationN-\a}
    \foreach \p in {v-\a-0,v-0-\a,v-\a-\b}
      \fill[black,opacity=.75] (\p) circle[radius=.78pt];
  }
  \foreach \p in {ei,ej,ek,ij,ik,jk,s}
    \fill (\p) circle[radius=1.1pt];

  % The two blocks. The coordinates v-a-b use (a,b)=(number at j,number at k).
  \coordinate (u)    at (v-3-3);  % 24u   = (18,3,3)
  \coordinate (turn) at (v-9-3);  % 24z_6 = (12,9,3)
  \coordinate (v)    at (v-9-11); % 24v   = (4,9,11)

  % First block: i to j with the k count fixed at 3.
  \draw[firstblock,transfer] (u) -- (turn);
  \foreach \jcount in {3,...,9}
    \fill[firstblock] (v-\jcount-3) circle[radius=1.0pt];
  \draw[firstblock,transfer,-stealth]
    ($(u)!.29!(turn)$) -- ($(u)!{2.5/6}!(turn)$);

  % Second block: i to k with the j count fixed at 9.
  \draw[secondblock,transfer] (turn) -- (v);
  \foreach \kcount in {3,...,11}
    \fill[secondblock] (v-9-\kcount) circle[radius=1.0pt];
  \draw[secondblock,transfer,-stealth]
    ($(turn)!.44!(v)$) -- ($(turn)!{4.5/8}!(v)$);

  \fill[firstblock] (u) circle[radius=1.45pt];
  \draw[draw=black!85,fill=white,line width=.8pt] (turn) circle[radius=1.7pt];
  \fill[secondblock] (v) circle[radius=1.45pt];
  \node[above=1.5pt,fill=white,inner sep=.6pt] at (u) {$u$};
  \node[left=2.2pt,fill=white,inner sep=.6pt] at (turn) {$z_6$};
  \node[below right=1pt,fill=blue!26,inner sep=.6pt] at (v) {$v=z_{14}$};
  \node[block label,text=firstblock,anchor=east] (firstlabel)
    at (2.12,4.56) {$i\to j$};
  \draw[firstblock!75,densely dotted,line width=.42pt]
    (firstlabel.east) -- ($(u)!.28!(turn)+(-.06,.015)$);
  \node[block label,text=secondblock,fill=blue!26] at (3.42,1.83) {$i\to k$};

  \node[right] at (ei) {$e_i$};
  \node[below,xshift=2pt] at (ej) {$e_j$};
  \node[below,xshift=-1pt] at (ek) {$e_k$};
  \node[right=2pt,yshift=-2pt,fill=blue!26,inner sep=.5pt] at (s) {$x^*$};
  \node[fill=blue!26,inner sep=.7pt] at (4.23,1.21) {$B^k$};
\end{tikzpicture}
\caption{A two-block path in $X^N$ from $u$ to $v$.}
\label{fig:stationary-two-blocks}
\end{figure}

\smallskip
\noindent
{\it Step 2. The Dirichlet problem.}
Let $K=\{e_1,e_2,e_3\}$.
At a state $z$, $\operatorname{supp}z=\{i:z_i>0\}$ is the set of strategies in use, and $M(Az)$ is the set of strategies with the highest payoff.
Let \(E\) be the set of Nash equilibrium states, that is,
\[
z\in E
\qquad\Longleftrightarrow\qquad
z_i>0\ \Longrightarrow\ (Az)_i=\max_j(Az)_j.
\]
On the edge from $e_i$ to $e_j$, $F_i-F_j$ has a single zero by strict coordination. 
A line of triple ties would give at most two strict winners. 
Thus, $E$ is finite.

For $f:X^N\to\mathbb R$, define
\[
(Pf)(z):=\sum_{y\in X^N}P^{N,\eta}(z,y)f(y)
=\sum_{i:z_i>0}\sum_{j=1}^3 z_i\,\sigma_j^\eta(\pi_i^N(z))\,
 f\!\left(z+\frac{e_j-e_i}{N}\right).
\]
Basically, $(Pf)(z)$ is the expected value of $f$ after one revision from $z$.
Fix $x\in X\setminus K$, set $S=E\cup\{x\}$, and take disjoint relative $\ell^1$-balls $U_a$ of radius $r$ about $a\in S$. 
For $U=\bigcup_{a\in S} U_a$ and $b\in S$, let $h_b$ solve
\[
\begin{cases}
 Ph_b=h_b\qquad&\text{in }X^N\setminus U,\\ 
 h_b=\mathbf1_{U_b}\qquad&\text{on }U.
\end{cases}
\]

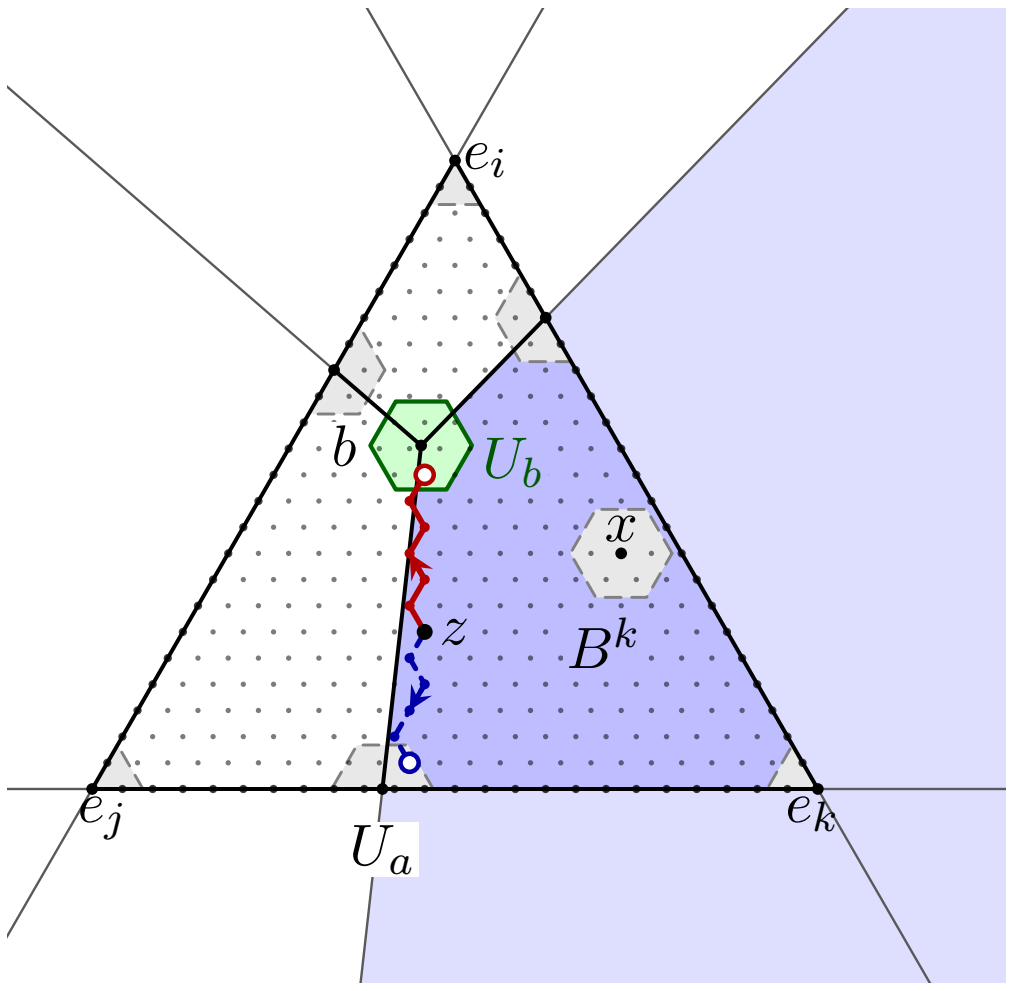
\begin{figure}[htbp]
\centering
\begin{tikzpicture}[
  x=8mm, y=8mm, line cap=round, line join=round,
  font=\small, every node/.style={inner sep=1.3pt},
  extension/.style={draw=black!65, line width=.45pt},
  zero set/.style={fill=black!9, draw=black!50,
    densely dashed, line width=.55pt},
  target set/.style={fill=green!19, draw=green!40!black,
    line width=.8pt},
  hit path/.style={draw=red!70!black, line width=1.05pt},
  other path/.style={draw=blue!65!black, densely dashed, line width=.95pt}]

  % The same simplex, tie points, and best-response regions as before.
  \coordinate (ej) at (0,0);
  \coordinate (ek) at (6,0);
  \coordinate (ei) at (3,{3*sqrt(3)});
  \coordinate (s)  at (2.72,2.84);
  \coordinate (ij) at ($(ej)!{2/3}!(ei)$);
  \coordinate (ik) at ($(ei)!.25!(ek)$);
  \coordinate (jk) at ($(ej)!.40!(ek)$);
  \coordinate (up)   at ($(s)!5!(ik)$);
  \coordinate (down) at ($(s)!2!(jk)$);
  \coordinate (xref) at (barycentric cs:ei=9,ej=2,ek=13);

  \begin{scope}
    \clip (-.70,-1.60) rectangle (7.55,6.45);
    \fill[blue!13] (s) -- (up) -- (9,9) -- (9,-3) -- (down) -- cycle;
    \fill[blue!26] (s) -- (ik) -- (ek) -- (jk) -- cycle;

    % U_a = {y in X : ||y-a||_1 < r}; choose b = s = x^*.
    % A relative l^1-ball is a hexagon, clipped at the simplex boundary.
    \def\ballr{.14}
    \begin{scope}
      \clip (ej) -- (ei) -- (ek) -- cycle;
      \foreach \c/\sty in {ei/zero set,ej/zero set,ek/zero set,
                            ij/zero set,ik/zero set,jk/zero set,
                            xref/zero set,s/target set}{
        \path[\sty]
          ($(\c)+({3*\ballr},0)$)
          -- ($(\c)+({1.5*\ballr},{1.5*sqrt(3)*\ballr})$)
          -- ($(\c)+({-1.5*\ballr},{1.5*sqrt(3)*\ballr})$)
          -- ($(\c)+({-3*\ballr},0)$)
          -- ($(\c)+({-1.5*\ballr},{-1.5*sqrt(3)*\ballr})$)
          -- ($(\c)+({1.5*\ballr},{-1.5*sqrt(3)*\ballr})$)
          -- cycle;
      }
    \end{scope}

    % The same N=24 lattice; v-a-b has counts (N-a-b,a,b).
    \def\populationN{24}
    \foreach \jcount in {0,...,\populationN}{
      \pgfmathtruncatemacro{\lastK}{\populationN-\jcount}
      \foreach \kcount in {0,...,\lastK}{
        \pgfmathtruncatemacro{\icount}{\lastK-\kcount}
        \fill[black,opacity=.52]
          (barycentric cs:ei=\icount,ej=\jcount,ek=\kcount)
          coordinate (v-\jcount-\kcount) circle[radius=.50pt];
      }
    }
    \foreach \a/\b in {ej/ei,ei/ek,ej/ek}
      \draw[extension] ($(\a)!-.5!(\b)$) -- ($(\a)!1.5!(\b)$);
    \draw[extension] ($(s)!6!(ij)$) -- (s) -- (up) (s) -- (down);
    \draw[line width=.75pt] (ej) -- (ei) -- (ek) -- cycle
                            (ij) -- (s) -- (ik) (s) -- (jk);
    \foreach \a in {0,...,\populationN}{
      \pgfmathtruncatemacro{\b}{\populationN-\a}
      \foreach \p in {v-\a-0,v-0-\a,v-\a-\b}
        \fill[black,opacity=.75] (\p) circle[radius=.78pt];
    }
    \foreach \p in {ei,ej,ek,ij,ik,jk,s,xref}
      \fill (\p) circle[radius=1.1pt];

    % Start outside U. Both paths stop at their first node in U.
    \coordinate (z) at (v-10-8);
    \def\hitnodes{10/7,9/7,9/6,8/6,8/5,7/5}
    \def\othernodes{11/8,11/9,12/9,13/9,13/10}
    \draw[hit path] (z)
      \foreach \a/\b in \hitnodes { -- (v-\a-\b) };
    \draw[other path] (z)
      \foreach \a/\b in \othernodes { -- (v-\a-\b) };
    \foreach \a/\b in \hitnodes
      \fill[red!70!black] (v-\a-\b) circle[radius=.95pt];
    \foreach \a/\b in \othernodes
      \fill[blue!65!black] (v-\a-\b) circle[radius=.95pt];
    \draw[hit path,-stealth] (v-9-7) -- (v-9-6);
    \draw[other path,-stealth] (v-11-9) -- (v-12-9);
    \draw[draw=red!70!black,fill=white,line width=.85pt]
      (v-7-5) circle[radius=1.7pt];
    \draw[draw=blue!65!black,fill=white,line width=.85pt]
      (v-13-10) circle[radius=1.7pt];
    \fill (z) circle[radius=1.5pt];

    \node[right=2pt,fill=blue!26,inner sep=.6pt] at (z) {$z$};
    \node[anchor=east,fill=white,inner sep=.6pt]
      at ($(s)+(-.50,0)$) {$b$};
    \node[text=green!35!black,fill=blue!26,inner sep=.6pt]
      at (3.48,2.70) {$U_b$};
    \node[below=6pt,fill=white,inner sep=.6pt] at (jk) {$U_a$};
    \node[above=1.5pt,fill=black!9,inner sep=.6pt] at (xref) {$x$};
    \node[right] at (ei) {$e_i$};
    \node[below,xshift=2pt] at (ej) {$e_j$};
    \node[below,xshift=-1pt] at (ek) {$e_k$};
    \node[fill=blue!26,inner sep=.7pt] at (4.23,1.21) {$B^k$};
  \end{scope}

  % Boundary data and the harmonic / hitting-probability interpretation.
  \node[anchor=west,text=green!35!black] at (8.65,5.31)
    {$h_b=1\quad\text{on }U_b\cap X^N$,};
  \node[anchor=west,text=black!70] at (8.65,4.12)
    {$h_b=0\quad\text{on }(U\setminus U_b)\cap X^N$,};
  \node[anchor=west,align=left] at (8.65,2.93)
    {$\displaystyle h_b(z)=\sum_{y\in X^N}P(z,y)h_b(y), \ z\notin U,$};
  \node[anchor=west] at (8.65,1.74)
    {$h_b(z)=\mathbb P_z(Z_{\tau_U}\in U_b)$, \
    $\tau_U=\inf\{m:Z_m\in U\}$.};
  %\draw[hit path,-stealth] (8.08,.15) -- (8.70,.15);
  % \node[anchor=west,font=\footnotesize] at (8.88,.15)
  %   {first hit in $U_b$};
  % \draw[other path,-stealth] (8.08,-.47) -- (8.70,-.47);
  % \node[anchor=west,font=\footnotesize] at (8.88,-.47)
  %   {first hit in $U_a$, $a\ne b$};
\end{tikzpicture}
\caption{The discrete Dirichlet function $h_b$.
The green neighborhood has boundary value $1$; all gray neighborhoods have boundary value $0$. 
The two sample paths start at $z$ and stop at their first visit to $U$.}
\label{fig:stationary-hb}
\end{figure}

Irreducibility gives the comparison principle and the uniqueness result. 
See Figure \ref{fig:stationary-hb}.
Define $\nu_a=\mu(U_a)$ and
\[
  p_{ab}=\frac{1}{\nu_a}\sum_{z\in U_a\cap X^N}\mu(z)\,Ph_b(z) \ge 0.
\]
Start the chain in $U_a$ with the conditional stationary distribution $\mu(z)/\nu_a$. 
Then, $p_{ab}$ is the probability that its next visit to $U$ after at least one move is in $U_b$.

Let $\bar h=\sum_{b\in S}h_b$. 
Since the balls $U_b$ are disjoint, $\bar h=1$ on $U\cap X^N$. 
Outside $U$, linearity gives $P\bar h=\bar h$. 
By uniqueness, $\bar h=1$ on $X^N$.
Now fix $a\in S$. 
Summing the definition of $p_{ab}$ over $b$ gives
\[
\sum_{b\in S}p_{ab}
=\frac{1}{\nu_a}\sum_{z\in U_a\cap X^N}\mu(z)\,P\bar h(z)
=\frac{\mu(U_a)}{\nu_a}=1.
\]
Thus, each row of $p$ is a probability distribution.

As $\mu P=\mu$, we obtain
\[
\begin{aligned}
(\nu p)_b
&=\sum_{a\in S}\nu_a p_{ab}\\
&=\sum_{z\in U\cap X^N}\mu(z)(Ph_b)(z)
=\sum_{z\in U\cap X^N}\mu(z)h_b(z)=\sum_{z\in U\cap X^N}\mu(z)\mathbf1_{U_b}\\
&=\mu(U_b)=\nu_b.
\end{aligned}
\]
Hence, $\nu p=\nu$.

\smallskip

\noindent {\it Step 3.}
We show that, for $a\ne b$,
\begin{equation}\label{eq:stationary-returns}
 \lim_{r\to0}\limsup_{N\to\infty,\,\eta\to0}|-\alpha\log p_{ab}-D(a,b)|=0.
\end{equation}

For the upper bound on $-\alpha\log p_{ab}$, fix $\varepsilon>0$.
Choose a polygonal path $\phi$ from $a$ to $b$ of action at most $D(a,b)+\varepsilon$, which does not enter $S\setminus\{a,b\}$. 
Subdivide $\phi$ into segments of $\ell^1$-length at most $h$, round their endpoints to $X^N$, and join them by the transfers above to obtain $\gamma$. 
On each piece, each coordinate gain is its positive endpoint increment. 
Freezing the rates gives
\[
 \limsup_{N\to\infty,\,\eta\to0}\Big(-\alpha\log\prod_\gamma P\Big)
 \le \int\cL(\phi,\dot\phi)\,dt+2\omega(2h)\operatorname{Var}_1(\phi),
\]
where $\omega$ is a common modulus of the rates. 
For small $r,h$, $\gamma$ misses the other balls.
From its last point $u\in U_a$ before it reaches $U_b$, iteration of the Dirichlet equation gives $Ph_b(u)\ge\prod_\gamma P$.
Recall that
\[
  p_{ab}=\frac{1}{\nu_a}\sum_{u\in U_a\cap X^N}\mu(u)\,Ph_b(u) \ge \frac{\mu(u)}{\nu_a}\,\prod_\gamma P.
\]
By \eqref{eq:stationary-grid},
\[
-\alpha\log(\mu(u)/\nu_a)\le(M+d)r+2\eta+\alpha\log|X^N|.
\]
Let $h,r,\varepsilon\to0$ to get the upper bound
\[
 \lim_{r\to0}\limsup_{N\to\infty,\,\eta\to0}-\alpha\log p_{ab}\le D(a,b).
\]

Next, we prove the lower bound.
Fix $\delta>0$ and let
\[
V(z)=D_{2\delta}(z,\overline U_b):=\inf_{y\in\overline U_b}D_{2\delta}(z,y).
\]
For $z_{ij}=z+(e_j-e_i)/N$ with $z_i>0$, the oscillation of each rate on $[z,z_{ij}]$ is at most $\delta$ for large $N$. 
Using this segment in $D_{2\delta}$ gives
\[
 N(V(z)-V(z_{ij}))\le [\ell_j(z)-\delta]_+=:s_j(z).
\]
We perturb $V$ by $O(\eta)$ to obtain a subsolution of $v\le-\alpha\log(Pe^{-v/\alpha})$ off $U$.
Write $C=X\setminus U$ and $g_j(z)=\max_i F_i(z)-F_j(z)$. 
Since $C\cap E=\emptyset$, 
\[
c:=\min_{z\in C}\max_j\min\{z_j,g_j(z)\}>0.
\]
Choose $0<2s<\min\{c,\min_{i\ne j}(F_i(e_i)-F_j(e_i))\}$. 
Let $\chi:[0,\infty)\to [0,1]$ be a smooth and nonincreasing cutoff function such that
\[
\chi(t)=
\begin{cases}
    1 \qquad &t\in [0,s],\\
    0 \qquad &t\in [2s,\infty).
\end{cases}
\]
Then, $\psi(z):=\sum_j(1-z_j)\chi(g_j(z))$ is smooth near $C$.
We claim that, for $z\in C$ and $i\in M(Az)$,
\begin{equation}\label{eq:stationary-strict}
 D\psi(z)\cdot(e_i-z)\le -c.
\end{equation}
At a unique winner $i$, if $\chi'(g_j(z))\ne0$, then $g_j(z)\in (s,2s)$, $\chi'(g_j)\le 0$, and
\[
Dg_j(z)\cdot (e_i-z)= F_i(e_i)-F_j(e_i)-g_j(z)> 2s-2s=0.
\]
Hence, 
\[
D\psi(z)\cdot(e_i-z)\le -1+\sum_j z_j\chi(g_j(z))\le-c.
\]
At an $i,j$ tie in $C$, the remaining index $k$ satisfies $z_k,g_k(z)\ge c$. 
Thus, $\psi(z)=1+z_k$ locally, and
\[
D\psi(z)\cdot (e_i-z) = D\psi(z)\cdot (e_j-z) = -e_k\cdot z = -z_k\le -c.
\]
Therefore, \eqref{eq:stationary-strict} holds.

Set 
\[
r_{ij}=
\begin{cases}
    z_i\sigma_j^\eta(\pi_i^N(z)) \qquad &z_i>0,\\
    0 \qquad &z_i=0.
\end{cases}
\]
Let $R_{ij}=r_{ij}e^{s_j(z)/\eta}=r_{ij}e^{[\ell_j(z)-\delta]_+/\eta}$. 
If $\ell_j(z)\le\delta$, then $R_{ij}=r_{ij}$.

If $\ell_j(z)>\delta$ and $z_i>0$, the definition of $d=d_\eta$ gives
\[
-\eta\log\sigma_j^\eta(\pi_i^N(z))\ge \ell_j(z)-d.
\]
Hence,
\[
0\le R_{ij}-r_{ij}
\le R_{ij}
\le z_i e^{-(\ell_j(z)-d)/\eta}\,e^{(\ell_j(z)-\delta)/\eta}
= z_i e^{-(\delta-d)/\eta}.
\]

As $z\to z_0$ in the joint limit, every limit of $R$ therefore has row sums $(z_0)_i$ and vanishes for $j\notin M(Az_0)$ by {\rm(U3)}.
Let $G=\exp\bigl((\eta\theta\psi-V)/\alpha\bigr)$.
By the Taylor expansion, for $z\in C\cap X^N$,
\begin{align*}
 \frac{PG(z)}{G(z)}
 &=\sum_{i:z_i>0}\sum_j r_{ij}
 \exp\!\left(\frac{V(z)-V(z_{ij})}{\alpha}\right)e^{\theta N(\psi(z_{ij})-\psi(z))}\\
 &\le\sum_{i:z_i>0}\sum_j R_{ij}e^{\theta N(\psi(z_{ij})-\psi(z))}\\
 &=\sum_{i:z_i>0}\sum_j R_{ij}\left(1+\theta D\psi(z)\cdot(e_j-e_i)
  +O(\theta^2+\theta/N)\right)\\
 &=\sum_{i:z_i>0}\sum_j (r_{ij}+o(1)) + \theta D\psi(z)\cdot \sum_{i:z_i>0}\sum_j R_{ij}(e_j-e_i) + O(\theta^2)\\
 &\le 1-c\theta+O(\theta^2)+o(1).    
\end{align*}
Fix $\theta>0$ small. 
Then, $PG\le G$ off $U$, and $G\ge h_b$ on $U$ since $\psi\ge0$ and $V=0$ on $U_b$.
By the comparison principle, 
\[
h_b\le G.
\]
Expanding $(Ph_b)(z)$ and collecting the coefficient of $h_b(y)$ gives
\[
 p_{ab}=\sum_{y\in X^N}\lambda_a(y)h_b(y),\qquad
 \lambda_a(y):=\sum_{z\in U_a\cap X^N}\frac{\mu(z)}{\nu_a}\,P(z,y).
\]
Here, $\lambda_a(y)>0$ only if $y$ is a neighbor of $U_a$. 
Since $h_b\le G$, this weighted average satisfies
\[
 p_{ab}\le \max_{\lambda_a(y)>0}G(y).
\]
Taking $-\alpha\log$ and using the lower bound for $V$ at each such
neighbor yields
\[
 -\alpha\log p_{ab}
 \ge \min_{\lambda_a(y)>0}\bigl(V(y)-\eta\theta\psi(y)\bigr)
 \ge D_{2\delta}(a,b)-M(r+1/N)-\eta\theta\|\psi\|_\infty .
\]
Take the joint limit, then $r\to0$ and $\delta\to0$. Thanks to Theorem~\ref{thm:main2}, $D_{2\delta}\to D$ as $\delta \to 0$. Thus, \eqref{eq:stationary-returns} holds.

\smallskip
\noindent {\it Step 4.}
By \eqref{eq:stationary-grid} and \eqref{eq:stationary-returns}, taking $r\to0$ slowly along the subsequence gives 
\[
-\alpha\log\nu_a\to J(a), \qquad
-\alpha\log p_{ab}\to D(a,b)
\]
for $a,b\in S$ with $a\ne b$.

For $y\in S\setminus K$, choose $i\in M(Ay)$. 
The segment from $y$ to $e_i$ lies in $B^i$ and only the $i$-th share increases. 
Thus, $D(y,e_i)=0$ and 
\[
-\alpha\log p_{y e_i}\longrightarrow D(y,e_i)=0.
\]
Now \(1-p_{yy}\) is the sum of all off-diagonal entries in row \(y\), so
\[
p_{y e_i}\le 1-p_{yy}=\sum_{b\ne y}p_{yb}\le1.
\]
Therefore,
\[
0\le-\alpha\log(1-p_{yy})
\le-\alpha\log p_{y e_i}\longrightarrow0.
\]
Let us now eliminate all indices in $S$ that are outside of $K\cup\{x\}$. 
Eliminating $\nu_y$ from $\nu p=\nu$ leaves the other weights invariant for the matrix
\[
 p'_{ab}=p_{ab}+\frac{p_{ay}p_{yb}}{1-p_{yy}},\qquad \text{ for } a,b\ne y .
\]
See Figure \ref{fig:state-elimination}.
For $a\ne b$, the limiting cost is 
\[
\min\{D(a,b),D(a,y)+D(y,b)\}=D(a,b).
\]

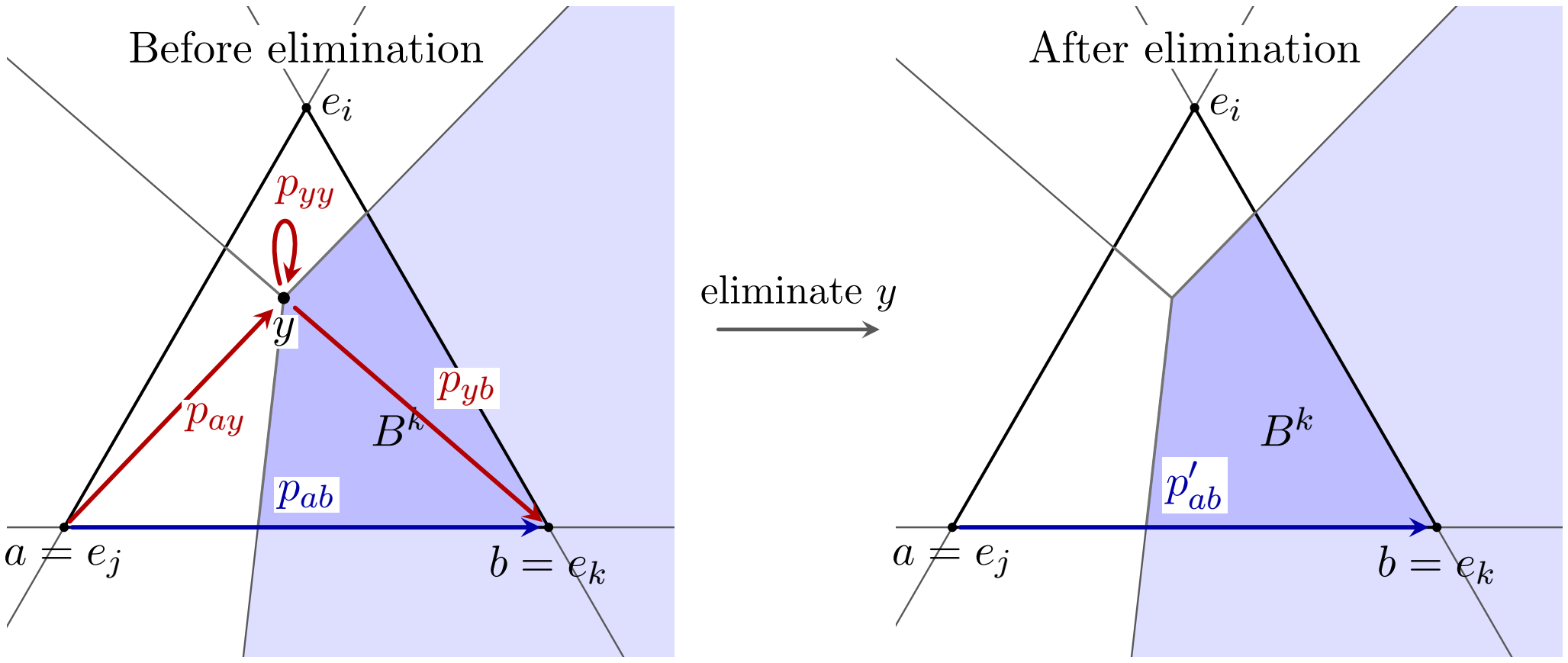
\begin{figure}[htbp]
\centering
\begin{tikzpicture}[
  x=7mm,
  y=7mm,
  line cap=round,
  line join=round,
  font=\small,
  every node/.style={inner sep=1.3pt},
  direct edge/.style={
    blue!65!black,
    line width=1.1pt,
    -stealth,
    shorten <=2pt,
    shorten >=2pt
  },
  via edge/.style={
    red!70!black,
    line width=1.1pt,
    -stealth,
    shorten <=2pt,
    shorten >=2pt
  },
  probability/.style={
    fill=white,
    inner sep=1pt
  },
  state/.style={
    circle,
    fill=black,
    inner sep=0pt,
    minimum size=3pt
  }
]

  %---------------------------------------
  % Left panel: before elimination.
  %---------------------------------------
  \begin{scope}

    \canonicalsimplex{e_i}{a=e_j}{b=e_k}

    % Auxiliary state y=x^*.
    \node[state] (aux) at (s) {};
    \node[below=4pt,fill=white,inner sep=.7pt]
      at (aux) {$y$};

    % Direct transition a -> b.
    \draw[direct edge]
      (ej)--node[probability,midway,above=3pt]
      {$p_{ab}$}(ek);

    % Transitions a -> y -> b.
    \draw[via edge]
      (ej)--node[probability,pos=.48,right=3pt]
      {$p_{ay}$}(aux);

    \draw[via edge]
      (aux)--node[probability,pos=.52,above right=2pt]
      {$p_{yb}$}(ek);

    % Self-loop at y.
    \path[via edge]
      (aux) edge[loop above,min distance=8mm] (aux);

    \node[probability,text=red!70!black]
      at (3,4.15) {$p_{yy}$};

    \node[fill=white,inner sep=1.5pt]
      at (3,5.95) {Before elimination};

  \end{scope}

  %---------------------------------------
  % Right panel: after elimination.
  %---------------------------------------
  \begin{scope}[shift={(11,0)}]

    \canonicalsimplex{e_i}{a=e_j}{b=e_k}

    % Effective transition after removing y.
    \draw[direct edge]
      (ej)--node[probability,midway,above=3pt]
      {$p'_{ab}$}(ek);

    \node[fill=white,inner sep=1.5pt]
      at (3,5.95) {After elimination};

  \end{scope}

  % Arrow between the panels.
  \draw[black!65,line width=.9pt,-stealth]
    (8.1,2.45)--(10.1,2.45);

  \node[above=3pt,font=\footnotesize]
    at (9.1,2.45) {eliminate $y$};

  % Effective transition formula.
  % \node at (8.5,-2.70)
  %   {$\displaystyle
  %     p'_{ab}
  %     =p_{ab}
  %      +p_{ay}\!\left(
  %        \sum_{m=0}^{\infty}p_{yy}^{\,m}
  %      \right)p_{yb}
  %     =p_{ab}+\frac{p_{ay}p_{yb}}{1-p_{yy}}.
  %   $};

\end{tikzpicture}
\caption{Eliminating the auxiliary state $y$.}
\label{fig:state-elimination}
\end{figure}

As $\nu p=\nu$, 
\[
\nu_x=\nu_x p_{xx}+\sum_{i=1}^3\nu_{e_i}p_{e_i x} \qquad \Longrightarrow \qquad \nu_x (1-p_{xx}) = \sum_{i=1}^3\nu_{e_i}p_{e_i x}.
\]
Now apply \(-\alpha\log\) to both sides. 
On the left-hand side,
\[
-\alpha\log\bigl(\nu_x(1-p_{xx})\bigr)
=-\alpha\log\nu_x-\alpha\log(1-p_{xx})
\longrightarrow J(x).
\]
On the right-hand side, 
\[
-\alpha\log (\nu_{e_i}p_{e_i x})\longrightarrow J(e_i)+D(e_i,x).
\]
Therefore, for $x\in X$,
\[
J(x)=\min_{1\le i\le3}\{J(e_i)+D(e_i,x)\}.
\]

Let $Q=(q_{ij})$ be the reduced transition matrix on $K$, and set, for $\{i,j,k\}=\{1,2,3\}$,
\[
W_i=q_{ji}q_{ki}+q_{jk}q_{ki}+q_{kj}q_{ji}.
\]
The tree formula gives 
\[
\frac{\nu_{e_i}}{\nu_{e_j}}=\frac{W_i}{W_j}.
\]
Since $-\alpha\log q_{ij}\to d_{ij}$, we have $-\alpha\log W_i\to t_i$.
Hence,
\[
J(e_i)-J(e_j)=t_i-t_j.
\]
Thus, for $x\in X$,
\[
J(x)=\min_i\{t_i+D(e_i,x)\}+C_0.
\]
Since $\min_X J=0$ and $D(e_i,e_i)=0\le D$, we have $C_0=-\min_i t_i$. 
This identifies every subsequential limit and proves \eqref{eq:intro-joint}.

\end{proof}

\section{Conclusion}

Recall that a central issue in the small-noise and large-population limits for exit costs and stationary distributions in population games is the distinction between convergence of local exponential rates and stability of global transition costs. 
The costs involve minimization over paths of unrestricted length, so small perturbations of the local rates may accumulate along candidate trajectories, which makes the stability questions extremely interesting and delicate. 

Under the uniform rate assumption \eqref{eq:exit-uniform}, Theorem~\ref{thm:general-exit} proves uniform convergence on the full simplex of the finite-noise cost of leaving a strict best-response region to its zero-noise counterpart. 
The result applies to continuous games with any finite number of strategies $n\ge2$ and a general class of choice protocols. 
It gives an affirmative answer to \cite[Question~1.5]{Tran}. 
A key ingredient is the explicit inner bound for the zero sublevel sets of $H^\eta$ in Lemma~\ref{lem:general-entropy-box}, combined with transfer and projection estimates near the boundary. 
This construction may also be useful in other state-constrained optimal control problems with degenerate Hamiltonians.

Theorem~\ref{thm:main2} identifies $D=D_*$ as a necessary and sufficient condition for uniform convergence of point-to-point costs for every protocol with the prescribed limiting rates satisfying \eqref{eq:exit-uniform}. 
This identity expresses stability of the minimal action under small downward perturbations of the local rates.
We verify it for strict three-action affine coordination games using the geometry of their best-response regions and a construction of approximate subsolutions near the tie sets.

For these three-action affine coordination games, Theorem~\ref{thm:intro-stationary} identifies the limiting stationary exponent as $N\to\infty$ and $\eta\to0$, with no restriction on the relative rates of the two limits. 
This resolves, for this class of games, Sandholm and Staudigl's open question \cite[Section~8.1]{SS} on the order of limits for stationary exponents, and establishes convergence along arbitrary joint limits.

A natural direction is to characterize more generally the games and rate functions for which $D=D_*$, particularly in strict affine coordination games with four or more actions. 
Understanding how higher-dimensional tie sets affect this stability would also provide a step toward extending the joint stationary limit.
The proof of Theorem~\ref{thm:intro-stationary} also relies on a Lyapunov function $\psi$ to obtain the comparison estimates for return probabilities. 
Here, \eqref{eq:stationary-strict} plays the key role.
Extending the present argument to games with more actions would therefore require a suitable Lyapunov construction in addition to the stability condition $D=D_*$.

\section*{Acknowledgments}
I thank Bill Sandholm for pointing out to me the problem of interchangeability of double limits in large deviations in games and for various enlightening discussions in 2018.

\section*{Code and data availability}
No code or data in this paper.

\section*{AI statement}
The author has been working on this project since Fall 2020 after finishing \cite{Tran}.
The author conceived, developed, and theoretically established all core ideas in this work. 

The author used ChatGPT 6 Astra to assist with the proof of Theorem~\ref{thm:intro-stationary}. 
The author also used ChatGPT 6 Astra to draw all the figures, to check, and to polish the proofs and the writing.

\end{document}